\documentclass{article}

\PassOptionsToPackage{hyphens}{url}
\usepackage{longtable}

\makeatletter
\IfFileExists{iclr2027/}{%
    \def\paperroot{.}%
    \def\input@path{{iclr2027/}}%
}{%
    \def\paperroot{..}%
}
\makeatother

\input{NEW/macros}

\usepackage{iclr2027_conference,times}
\usepackage{lmodern}

\iclrfinalcopy

\usepackage{placeins}

\crefname{prop}{proposition}{propositions}
\Crefname{prop}{Proposition}{Propositions}

\newcommand{\omege}{{\bw}}
\newcommand{\thete}{{\btheta}}

\newcommand{\dw}{{d_{w}}}
\newcommand{\dz}{{d_{z}}}
\newcommand{\dx}{{d_{x}}}

\newcommand{\pre}{{\textup{pre}}}
\newcommand{\tune}{{\textup{tune}}}

\newcommand{\te}{{\textup{te}}}
\newcommand{\val}{{\textup{val}}}

\newcommand{\VaR}{\textup{VaR}}

\newcommand{\st}{\textup{s.t.}}
\newcommand{\1}{\mathbf{1}}
\newcommand{\methodidx}{\mathsf{m}}

\title{Pretrain-Then-Calibrate:\\
Enhancing Optimality-Feasibility Tradeoff in \\
Chance-Constrained\hspace{0.11em}Contextual\hspace{0.11em}Optimization}

\author{
    Haixiang Lan$^{1}$ \quad
    Tianyu Wang$^{2,3}$ \quad
    Henry Lam$^{1}$ \\
    $^{1}$Columbia University \\
    $^{2}$Harvard Business School \\
    $^{3}$The Chinese University of Hong Kong \\
    \texttt{\{haixiang.lan,henry.lam\}@columbia.edu} \\
\texttt{tywang@se.cuhk.edu.hk}
}

\begin{document}

\maketitle

\begin{abstract}
Contextual optimization, or decision-focused learning, aims to learn context-based decision rules for downstream decision-making tasks. In addition to maintaining statistical efficiency like in conventional supervised learning, this problem entails delicate interplays with optimization tractability and the effectiveness of data-optimization integration. In this paper, we consider \emph{chance-constrained} contextual optimization where, in addition to an optimality criterion, the decision rule also satisfies a high-probability-enforced risk criterion. Natural attempts to integrate chance-constraint methods with established contextual optimization pipelines suffer from a high price of optimality in exchange for an adequate feasibility guarantee. This motivates us to propose a
\emph{pretrain-then-calibrate} framework to significantly enhance the optimality-feasibility tradeoff. Specifically, our framework translates any heuristic decision rules into rigorous statistically feasible rules via what we call a \emph{feasibility calibrator}, constructed from a careful interpolation against a safe reference rule to possess certifiable joint feasibility-optimality guarantees. At a high level, our approach exploits the low-dimensional interpolation from readily obtainable good heuristics, and is advantageously model-agnostic, modular and consequently implementation-friendly. Furthermore, our pretrain-then-calibrate framework yields solutions that achieve good objective performance and moderate feasibility guarantees in practice, leading to improved optimality-feasibility tradeoffs across a variety of empirical studies. In synthetic and real-data experiments on inventory control and portfolio optimization, our solutions lead to significantly lower operational costs than a range of benchmarks, including conformal and (distributionally) robust optimization methods, without sacrificing feasibility.
\end{abstract}

\section{Introduction}\label{sec:introduction}
Contextual optimization builds data-to-decision pipelines that optimize decisions based on pre-observed covariate or contextual information~\citep{bertsimas2020predictive,sadana2025survey,elmachtoub2022smart}. This problem, also known as decision-focused learning, can be viewed as a generalization of classical supervised learning, with downstream optimization performance as the solution quality criterion. At a high level, the goal is to obtain a data-driven \emph{decision rule}
that maps context to a good decision; for example, an inventory rule maps
demand signals to an order, and a portfolio rule maps market information to
an asset allocation. 

In this paper, we especially focus on \emph{chance-constrained} contextual optimization, which is widely applied across operations management areas. We refer readers to more details in Chapter 4 of \cite{shapiro2021lectures}. Namely, we seek a decision rule that not only performs well according to an
optimality criterion, but also satisfies a constraint that typically represents
a risk criterion and is itself subject to uncertainty. A natural way to
formulate such problems is through a so-called chance
constraint, i.e., the decision needs to satisfy an uncertain ``safety'' condition with high probability. 

While there has been an array of approaches, chance-constrained optimization is, first of all,
generally intractable: even for simple (such as linear) safety conditions,
the associated chance constraint can easily be nonconvex unless very
restrictive distributional assumptions hold \citep{ben2009robust}.
To this end, the majority of the literature aims to find solutions that are
feasible with statistical confidence while avoiding excessive conservatism,
which can worsen objective performance. A common method is robust
optimization \citep{bertsimas2011theory,hong2021learning}, which considers the worst-case parameter value over an
uncertainty or ambiguity set that captures a high-likelihood region of
the uncertainty. 
Another popular approach is scenario optimization that 
uses samples to approximate the
constraint~\citep{campi2018scenarioapproach}.
Both robust optimization and
scenario optimization have a range of variants designed to reduce
conservatism, primarily by tuning hyperparameters such as the
set size and the number of scenarios.

Despite the above progress, extending these methods to contextual settings
presents substantial challenges in attaining a desirable \emph{optimality--feasibility tradeoff}. Major approaches in contextual optimization focus
on the objective level~\citep{bertsimas2020predictive,qi2026integrated,zhang2026padr}.
When deterministic constraints are present, we can use a Lagrangian reformulation
\citep{fioretto2020lagrangian} or smooth the discontinuous indicators \citep{pena2020solving,chamon2020probably}.
When uncertainty is present in the constraint, however, these techniques do not automatically ensure feasibility and, to this end, the guarantees associated
with established chance-constraint methods and contextual
optimization methods are generally incompatible. 
A naive adoption of the uncertainty set in the contextual setting, e.g., incorporating the context in the set with a high-probability conditional  coverage~\citep{patel2024conformal,wang2023learning,im2025smart} is conservative.
That is, achieving statistical feasibility might come with a high cost of optimality. 

\begin{figure}[!htbp]
    \centering
    \includegraphics[width=.7\linewidth]{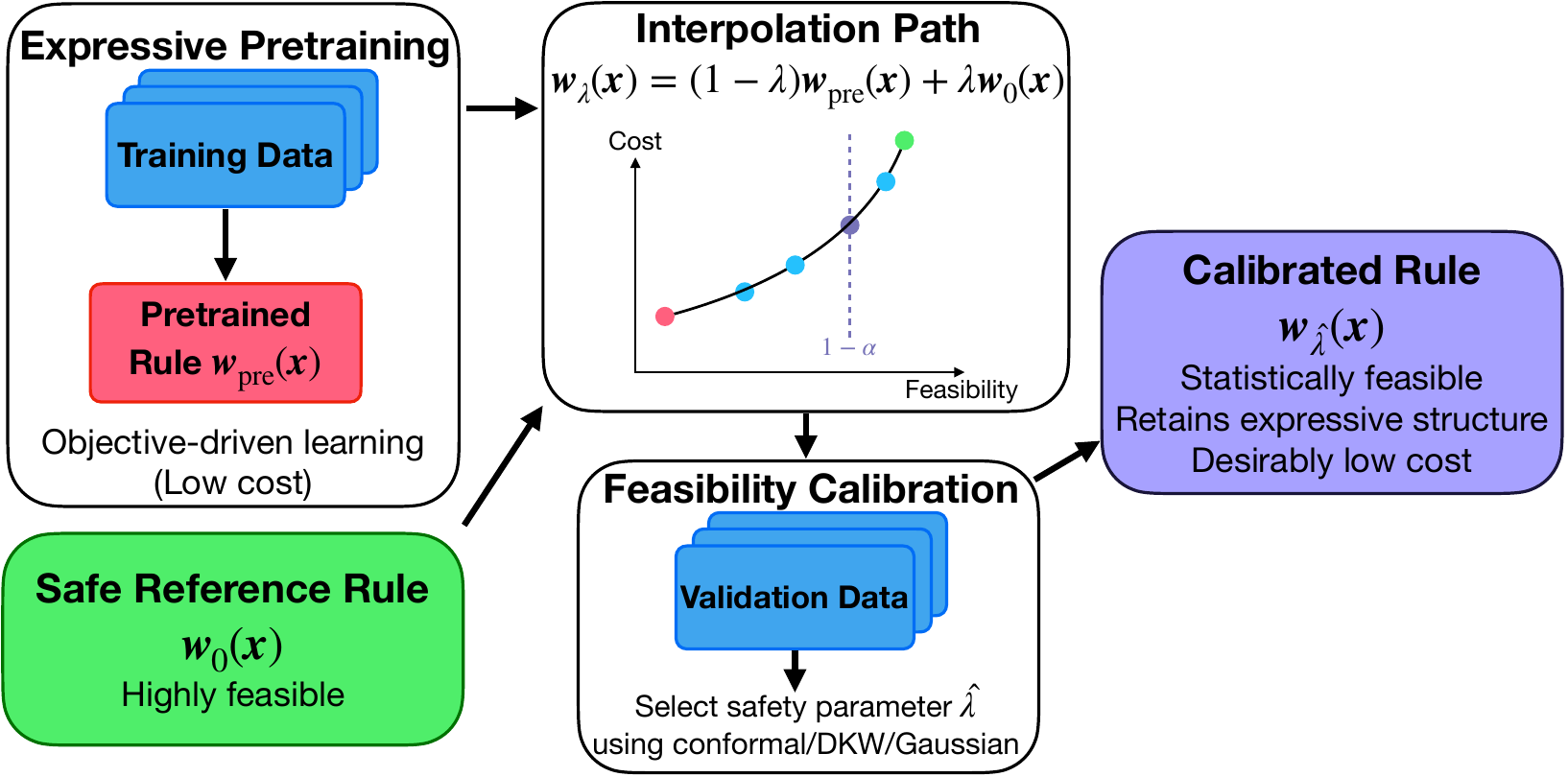}
    \caption{Pretrain-Then-Calibrate Pipeline Illustration}
    \label{fig: pretrain then calibrate pipeline}
\end{figure}

\textbf{Main Idea and Contributions.} Motivated by the above challenges, we propose a \emph{pretrain-then-calibrate} framework that, at a high level, converts a pretrained decision rule under any feasibility heuristic into a rigorously feasibility-guaranteed rule. We describe our pipeline in Figure \ref{fig: pretrain then calibrate pipeline}. 

To explain this, note that, while it is difficult to obtain contextual feasibility guarantees due to the methodological incompatibility described above, obtaining a good heuristic decision is relatively much easier to do. These heuristics include, importantly, end-to-end decision rules that directly leverage modern neural network architectures and other AI models. The challenge mostly lies in the high optimality price to pay if one needs to refine the training algorithm directly to attain rigorous feasibility. In this regard, we take a novel path of \emph{not} refining the training algorithm directly, but instead conducting a light-weighted ``boosting'' of any pretrained feasibility-heuristic decision rule to equip it with concrete confidence guarantees. Therefore, our pretrain-then-calibrate framework converts general powerful objective-driven decision rules into rigorously feasible rules, without sacrificing much on the optimality side.

More specifically, our framework calibrates a pretrained decision rule via two ingredients. First is the interpolation with a reference rule that is always safe. In many common problems, we will see that such a reference rule naturally exists. Second is a \emph{feasibility calibrator} to obtain the value of the interpolating parameter. Depending on the type of target statistical guarantee, we provide four corresponding statistically efficient calibrators: a
Dvoretzky--Kiefer--Wolfowitz (DKW) calibrator has a distribution-free high confidence guarantee
independent of both the complexity of the pretrained decision-rule class and the number of interpolated parameters; two (normalized and unnormalized) Gaussian calibrators use covariance to obtain high confidence data-dependent feasibility guarantees; and a conformal calibrator controls the expected violation probability. For  these calibrators, we establish joint optimality-feasibility guarantees along the interpolation path. 


Our approach has several significant benefits that we will illustrate in the sequel. First, it is \emph{statistically efficient} compared to directly modified training algorithms because we exploit the low-dimensionality of the interpolation path. Importantly, this dimension is very carefully chosen so that a monotonicity pattern is ensured: The decision rule is always ``more'' feasible as the parameter varies towards the reference rule, which then guarantees and facilitates the search of an ultimate statistically feasible decision. Second, it is \emph{agnostic} to the feasibility-heuristic, in the sense that the interpolation and the calibrator work whatever heuristic decision we begin with. Third, it is easy to use in practice, since our methodology is entirely \emph{modular} and can be applied simply as an add-on to the heuristic. In numerical experiments, our calibrator significantly outperforms existing benchmarks on real-world datasets drawn from newsvendor and portfolio optimization problems.

To this end, our approach is easy to implement in practice, yet with theoretical guarantees essentially at the same level as existing chance-constraint methods. We give a more detailed literature review in Appendix~\ref{sec:related-work}, including contextual optimization, chance-constrained optimization, conformal and (distributionally) robust approaches, and constrained machine learning. 

\section{Methodology}\label{sec:methodology}
We formulate the chance-constrained contextual optimization problem and describe our pretrain-then-calibrate framework. Consider a decision variable $\omege\in\Omega\subseteq\RR^\dw$ where $\Omega$ is convex, an uncertain parameter $\bz\in\cZ\subseteq\RR^\dz$, and an observed context $\bx\in\cX\subseteq\RR^\dx$. Let $c(\omege,\bz)$ be the cost and
$g(\omege,\bz)\leq0$ the constraint. 
We aim to find a decision rule $\omege(\cdot)\in\cH$ solving
\begin{align}
\label{eq: e2e so}
\begin{split}
\min_{\omege(\cdot)\in\cH}\quad &\EE[c(\omege(\bx),\bz)]\\
\st\quad &\PP\{g(\omege(\bx),\bz)\leq0\}\geq1-\alpha,
\end{split}
\end{align}
where $\cH$ is the decision-rule class and $\alpha\in(0,1)$ is the allowed violation probability. The expectation and probability are taken over the unknown joint distribution of $(\bx,\bz)$. A joint requirement on several constraints can be expressed through $g=\max_i g_i$. For example, in portfolio optimization, $g\!\left(\bw,\bz\right)\leq0$ means the portfolio return does not fall below a prescribed threshold, and $-c(\omege,\bz)$ denotes the portfolio return.

\paragraph{Pretraining.}
Given training data $\cD_n:=\{(\bx_i,\bz_i)\}_{i=1}^n$, assume we already get a pretrained rule $\omege^\pre:\cX\to\Omega$ from some procedure, such as empirical constrained optimization, smoothing, Lagrangian, and predict-then-optimize. This pretrained rule is supposedly good in terms of optimality performance thanks to the strengths of these existing methods (In Appendix~\ref{sec:training-generalization}, we present the performance guarantee for empirical constrained optimization as an example). We denote $\mathscr T$ as the sigma-field generated by training data, which we need to describe further our framework.

\paragraph{Reference rule and interpolation path.}
We assume there is a known reference rule
$\omege_0:\cX\to\Omega$ satisfying
$g(\omege_0(\bx),\bz)\leq0$ almost surely. In practice, it can be obtained by combining known support bounds with a feasible decision that satisfies the constraint over that support. Its construction depends on the application and can use context-specific bounds when available.

We construct a collection of convex combinations
\begin{align}\label{eq: interpolation path}
    \omege^\tune_\lambda(\bx)
=(1-\lambda)\omege^\pre(\bx)+\lambda\omege_0(\bx),
\qquad \lambda\in[0,1].
\end{align}

We call $\lambda$ the \emph{safety parameter}. We construct a finite grid $0\leq\lambda_1<\cdots<\lambda_p=1$ and set 
\begin{align*}
\omege_j:=\omege^\tune_{\lambda_j},\quad
R_j:=\PP\rbr{g\rbr{\omege_j\rbr{\bx},\bz}\leq0\mid\mathscr T},\quad
C_j:=\EE\sbr{c\rbr{\omege_j\rbr{\bx},\bz}\mid\mathscr T}.
\end{align*}
We call $\omege_1,\ldots,\omege_p$ \emph{path candidates}. Here $R_j$ is the population constraint-satisfaction probability and $C_j$ is its expected cost evaluated at $\omege_j$. The final path candidate $\omege_p=\omege_0$ is the reference rule.

Intuitively, the interpolation path provides a smooth transition on the decision space from the pretrained rule, which supplies objective performance, to a reference rule that provides an almost-surely safe endpoint. The safety parameter $\lambda$ measures the adjustment toward the reference
rule. Convexity of $\Omega$ keeps the interpolated rule
in the decision space, and convexity of $g(\cdot,\bz)$ makes constraint
satisfaction \emph{nested} as the safety parameter $\lambda$ increases (formalized in Section \ref{sec:scalar-path-setup}). 
Calibration
can therefore evaluate a one-dimensional family and select a proper safety adjustment. 
The interpolation path (1) explicitly exposes the
optimality--feasibility tradeoff between the pretrained and
reference rules; and (2) is computationally efficient since it directly works on the decision space and does not update pretrained model parameters. 

\paragraph{Feasibility calibration.}
We use i.i.d. validation data $\cD_\val:=\cbr{\rbr{\bx_i^\val,\bz_i^\val}}_{i=1}^{n_\val}$  to select a proper safety parameter $\lambda\in\cbr{\lambda_j}_{j=1}^p$ using our four calibrators introduced in Section \ref{sec:four-scalar-calibrators}. For validation sample $i$ and the candidate $j$, let
$Y_{ij}:=\one\cbr{g\rbr{\omege_j\rbr{\bx_i^\val},\bz_i^\val}\leq0}$ and define
\begin{equation}\label{eq:validation-empirical-error}
\resizebox{\linewidth}{!}{$\displaystyle
\rbr{\widehat R_j,\widehat C_j}:=n_\val^{-1}\sum_{i=1}^{n_\val}
\rbr{Y_{ij},c\rbr{\omege_j\rbr{\bx_i^\val},\bz_i^\val}},\quad
\widehat\Sigma_{jk}:=n_\val^{-1}\sum_{i=1}^{n_\val}Y_{ij}Y_{ik}-\widehat R_j\widehat R_k,\quad
\widehat\sigma_j^2:=\widehat\Sigma_{jj}.
$}
\end{equation}
Here $\widehat R_j$ and $\widehat C_j$ are the empirical validation counterparts of $R_j$ and $C_j$.
Matrix $\widehat\Sigma$ is the empirical covariance matrix of
constraint-satisfaction indicators, and $\widehat\sigma_j^2$ is
empirical variance for candidate $j$.

\subsection{Four Calibrators}\label{sec:four-scalar-calibrators}

We design four feasibility calibrators as follows: conformal risk calibrator ($\methodC$), DKW calibrator ($\methodD$), normalized
Gaussian calibrator ($\methodN$), and unnormalized Gaussian calibrator
($\methodU$), targeting on different requirements and guarantees. Let \(\beta\in(0,1/2)\) denote the target failure probability for high-confidence calibration.

\paragraph{Conformal risk calibration ($\methodC$).}
We apply conformal risk control \citep{angelopoulos2024conformal} to the
binary violation indicators $1-Y_{ij}$. 
When $\alpha\geq1/(n_\val+1)$, select
$j_{\methodC}^*:=\min\cbr{j\in[p]:
(1+\sum_{i=1}^{n_\val}(1-Y_{ij}))/(n_\val+1)\leq\alpha}$.
The reference rule makes this set nonempty. Selecting the first passing
candidate gives the smallest adjustment satisfying the criterion. This
choice controls expected violation; its objective value depends on how
cost varies along the path. If $\alpha<1/(n_\val+1)$, set
$j_{\methodC}^*=p$.

Next, the three methods $\methodidx \in \{\methodD,\methodN,\methodU\}$ share the path selection procedure as described in \Cref{alg: scalar decision rule calibration}. That is, they select the candidate with the smallest validated cost that achieves the lower confidence bound. For each method $\methodidx$, the confidence bound depends on a parameter $M_j^{\methodidx}$ defined as follows.
\begingroup
\small
\SetAlgoSkip{}
\begin{algorithm}[H]
\caption{High-Confidence Path Selection}
\label{alg: scalar decision rule calibration}
\textbf{Input:} $\{\widehat R_j,\widehat C_j,M_j^{\methodidx}\}_{j\in\sbr{p}}$, where $M_j^{\methodidx}$ is defined in~\eqref{eq:margin-D} and~\eqref{eq:margin-N} respectively\par
\textbf{Step 1:} $\widehat\cJ_{\methodidx}\leftarrow
\cbr{j\in\sbr{p}:\widehat R_j-M_j^{\methodidx}\geq1-\alpha}$.\par
\textbf{Step 2:} If $\widehat\cJ_{\methodidx}\neq\varnothing$, choose
$j_{\methodidx}^*\in\argmin_{j\in\widehat\cJ_{\methodidx}}\widehat C_j$;
otherwise, set $j_{\methodidx}^*\leftarrow p$.\par
\KwOut{$\omege_{j_{\methodidx}^*}$.}
\end{algorithm}
\endgroup

\paragraph{DKW calibration ($\methodD$).}
This method applies when
$Y_{i1}\leq\cdots\leq Y_{ip}=1$ (which holds when $g$ is convex, formalized by Assumption \ref{assumption: convexity g} under Lemma \ref{lemma:safety-path-nesting}). Each validation sample $i$ has a first-satisfaction index, and $\widehat R_j$ is
the empirical distribution function of these indices evaluated at $j$.
The one-sided DKW inequality \citep{massart1990tight} controls this empirical distribution
simultaneously at all candidates. For each $j \in [p]$, we compute the common margin independent of grid point number:
\begin{equation}\label{eq:margin-D}
M_j^{\methodD}:=\sqrt{\log\rbr{1/\beta}/(2n_\val)}.
\end{equation}

\paragraph{Gaussian calibration ($\methodN$ and $\methodU$).}
These calibrators apply the Gaussian validation schemes of
\citep{lam2019combating,chen2021learning} to the
constraint indicators of decision rules. 
Gaussian calibration uses the estimated covariance of these
indicators to account for their dependence. The normalized calibrator scales each margin by the candidate's empirical standard deviation, and the unnormalized calibrator uses a common margin. For every $j \in [p]$, we compute the margins:
\begin{equation}\label{eq:margin-N}
M_j^{\methodN}:={q^{\methodN}_{1-\beta}\widehat\sigma_j}/{\sqrt{n_\val}}, \quad M_j^{\methodU}:={q^{\methodU}_{1-\beta}}/{\sqrt{n_\val}}.
\end{equation}
where $\widehat\sigma_j$ is defined in~\eqref{eq:validation-empirical-error}, and the quantities $q^{\methodN}_{1-\beta}, q^{\methodU}_{1-\beta}$ are computed by the quantiles of the candidate's empirical standard deviation ($\methodN$) or the probability unit ($\methodU$). Formally, 
\begin{equation*}
\resizebox{\textwidth}{!}{$\displaystyle
q^{\methodN}_{1-\beta}:=\inf\cbr{q:\PP\rbr{
\max_{j\in\widehat\cJ_+}\frac{Z_j}{\widehat\sigma_j}\leq q
\,\middle|\,\cD_\val,\mathscr T}\geq1-\beta},
\qquad
q^{\methodU}_{1-\beta}:=\inf\cbr{q:\PP\rbr{
\max_{j\in\sbr{p}}Z_j\leq q
\,\middle|\,\cD_\val,\mathscr T}\geq1-\beta}.
$}
\end{equation*}
Here, $Z\sim\cN\rbr{0,\widehat\Sigma}$ with $\widehat\Sigma$ defined in~\eqref{eq:validation-empirical-error}, and  $\widehat\cJ_+:=\cbr{j\in\sbr{p}:\widehat\sigma_j>0}$. In the definition of $q^{\methodN}_{1-\beta}$, if $\widehat\cJ_+=\varnothing$, we have $q^{\methodN}_{1-\beta}=0$. Since $\beta<1/2$, the values $q^{\methodN}_{1-\beta}, q^{\methodU}_{1-\beta}$ and all three margins $M_j^{\methodD}$, $M_j^{\methodN}, M_j^{\methodU}$ are nonnegative. The quantiles, which are depicted as exact conditional quantiles above, can be well approximated by straightforward Gaussian vector simulation in implementation.

\textbf{Rationale of Feasibility Calibrators.} The four calibrators aim to achieve statistical feasibility without strongly degrading optimality via: (1) the pretrained rule, including end-to-end neural network architectures, often already supplies desirable objective performance; and (2) $\methodD$, $\methodN$ and $\methodU$ are cost-aware calibrators in the sense that they select a $\lambda$ with the lowest validated cost among those candidates whose validated feasibility reaches $1-\alpha$. The feasibility check is carefully formulated to account for the validation error of order $O(1/\sqrt{n_\val})$ by the margin inflation $M_j^{\methodD},M_j^{\methodN},M_j^{\methodU}$. On the other hand, $\methodC$ chooses the smallest safety parameter passing a conformalized feasibility criterion. Although $\methodC$ is not cost-aware in its design, its thinner $O(1/n_\val)$ margin often empirically leads to better optimality, but with a weakened statistical confidence of feasibility.

\textbf{Relative Strengths of Feasibility Calibrators.} Compared to existing literature, our methodology aims for a more desirable statistical-computational balance. Direct constrained learning methods \citep{fioretto2020lagrangian,chamon2020probably} focus on coming up with pretrained rules with desirable optimality, but with heuristic feasibility attainments. Projection, hard constraint repair methods \citep{liang2024homeomorphic,constante2025enforcing}, as well as (distributionally) robust optimization approaches \citep{wang2023learning,patel2024conformal}, are over-conservative due to their worst-case design and consequently sacrifice optimality substantially. In our pretrain-then-calibrate framework, we do not first look for rigorous feasibility for the pretrained rule, so that we can leverage good heuristics with strong optimality performance. Then, we utilize validation mechanism as a bridge to effectively adjust the optimality-superior rule. Our interpolation construction that uses a simple convex combination on a low-dimensional path results in significant gain in the statistical effectiveness in attaining feasibility than updating high-dimensional pretrained model parameters.

\section{Theoretical Guarantees for Feasibility Calibration}
\label{sec:main-results}\label{sec:scalar-tuning}
We first establish concretely the aforementioned nesting behavior of constraint satisfaction along the
interpolation path. Leveraging this, we develop theoretical guarantees for our four feasibility calibrators, including statistical confidence on feasibility and joint optimality-feasibility guarantees.


\subsection{Behavior of Interpolation Path}\label{sec:scalar-path-setup}

We assume the convexity of the decision space and the constraint, and the existence of the reference decision rule $\omege_0(\cdot)$.
\begin{assumption}[Convexity and existence of a safe reference decision]
\label{assumption: convexity g}
The decision space $\Omega$ is convex. For every $\bz\in\cZ$,
$g\rbr{\cdot,\bz}$ is convex on $\Omega$. Moreover, there exists a function
$\omege_0:\cX\to\Omega$ such that $g\rbr{\omege_0(\bx),\bz}\leq 0$ almost surely.
\end{assumption}

Recall that within the interpolation path, $\lambda=0$ recovers
the pretrained rule and $\lambda=1$ recovers the reference rule. We call the
path \emph{nested} when
$\cbr{g\rbr{\omege^\tune_\lambda\rbr{\bx},\bz}\leq0}\subseteq \cbr{g\rbr{\omege^\tune_{\lambda'}\rbr{\bx},\bz}\leq0}$ for every
$\lambda\leq\lambda'$. Under Assumption \ref{assumption: convexity g}, we have the following nesting property.
\begin{lemma}[Nesting along the interpolation path]\label{lemma:safety-path-nesting}
Under Assumption \ref{assumption: convexity g}, for candidates in
\Cref{sec:scalar-path-setup}, we have $\cbr{g\rbr{\omege_j\rbr{\bx},\bz}\leq0}
\subseteq
\cbr{g\rbr{\omege_k\rbr{\bx},\bz}\leq0}$ when $j<k$.
Hence, $R_1\leq\cdots\leq R_p=1$.
\end{lemma}

Lemma \ref{lemma:safety-path-nesting} provides the key structure underlying our conformal and DKW calibrators in Theorems \ref{thm: conformal tuning expected risk} and \ref{thm: validation feasibility optimality}. For the nesting property, Assumption~\ref{assumption: convexity g} is sufficient but unnecessary. We can further relax the condition that there exists a safe reference decision almost surely to a high probability, with details in Appendix~\ref{appendix:approx-safe-reference}. The convexity condition in Assumption~\ref{assumption: convexity g} can be relaxed to the so-called star-shaped conditions with details in Appendix~\ref{appendix:star-shape}.

\subsection{Theoretical Guarantees}\label{sec:scalar-calibration-guarantees}
We develop guarantees for our four calibrators in Section \ref{sec:four-scalar-calibrators}: expected violation
 for $\methodC$, and high-confidence feasibility and pathwise
optimality for $\methodD$, $\methodN$, and $\methodU$.

\begin{theorem}[Conformal expected violation calibration]\label{thm: conformal tuning expected risk}
Under Assumption \ref{assumption: convexity g},  conditional on
$\mathscr T$ almost surely, $\EE_{\cD_\val}[1-R_{j_{\methodC}^*}\mid\mathscr T]\leq\alpha$.
\end{theorem}

This is an in-expectation guarantee: over the joint distribution of validation data and a fresh
independent pair $(\bx,\bz)$, the selected rule violates the constraint with
probability at most $\alpha$. 
Let
$\widetilde\alpha:=\min\cbr{\alpha,1-\alpha}$. For universal constants
$K_{\rm G},k_{\rm G}>0$, define
\begin{align*}
\mathfrak E_{\methodD}&:=0,\qquad
\mathfrak E_{\methodU}:=K_{\rm G}\rbr{\frac{\log^7\rbr{p n_\val}}
{n_\val\widetilde\alpha}}^{1/6}
+p\exp\rbr{-k_{\rm G} n_\val\widetilde\alpha},\\
\mathfrak E_{\methodN}&:=K_{\rm G}\cbr{
\rbr{\frac{\log^7\rbr{p n_\val}}
{n_\val\widetilde\alpha}}^{1/6}
+\frac{\log^2\rbr{p n_\val}}{\sqrt{n_\val\widetilde\alpha}}
+p\exp\!\rbr{-k_{\rm G}\rbr{n_\val\widetilde\alpha}^{2/3}}}
+p\exp\!\rbr{-k_{\rm G} n_\val\widetilde\alpha}.
\end{align*}

\begin{theorem}[Feasibility and pathwise optimality of validation selection]
\label{thm: validation feasibility optimality}
Fix $\methodidx\in\cbr{\methodD,\methodN,\methodU}$. For $\methodidx=\methodD$,
suppose Assumption \ref{assumption: convexity g} holds; for
$\methodidx\in\cbr{\methodN,\methodU}$, $p n_\val\geq2$. Conditional
on $\mathscr T$, we have:
\begin{enumerate}[label=(\roman*),leftmargin=*]
\item \emph{Feasibility.}
$\PP_{\cD_\val}\rbr{R_{j_{\methodidx}^*}\geq1-\alpha\mid\mathscr T}
\geq1-\beta-\mathfrak E_{\methodidx}$.

\item \emph{Pathwise optimality.} Suppose
$\abr{c(\omege,\bz)}\leq B_c$ for every $\omege\in\Omega$ and $\bz\in\cZ$.
Let $\delta\in\rbr{0,1}$, set
$\kappa_{\methodD}:=1$ and $\kappa_{\methodN}=\kappa_{\methodU}:=p$.
If $\eta_{\methodidx}^{R}\leq\alpha$, then
\[\PP_{\cD_\val}\rbr{C_{j_{\methodidx}^*}\leq
\min_{j:\,R_j\geq1-\alpha+\eta_{\methodidx}^{R}}C_j
+\varepsilon_{\rm cost}\,\middle|\,\mathscr T}
\geq1-\delta,\]
where $\eta_{\methodidx}^{R}:= \sqrt{\frac{\log\rbr{\kappa_{\methodidx}/\beta}}{2n_\val}}+\sqrt{\frac{\log\rbr{2\kappa_{\methodidx}/\delta}}{2n_\val}},
\varepsilon_{\rm cost}:=2B_c\sqrt{\frac{2\log\rbr{4p/\delta}}{n_\val}}$.
\end{enumerate}
\end{theorem}

Part (i) gives $\methodD$ a finite-sample feasibility guarantee at
confidence level $1-\beta$; the guarantees for $\methodN$ and
$\methodU$ include Gaussian-approximation errors. In part (ii), the margin
$\eta_{\methodidx}^{R}$ covers calibration and estimation errors; for
$\methodD$ it does not depend on the number of candidates. Under the assumptions of part (ii), both guarantees hold simultaneously
with probability at least
$1-\beta-\mathfrak E_{\methodidx}-\delta$.
The objective bound compares with the best path candidate whose safety
probability exceeds the target by $\eta_{\methodidx}^{R}$. This margin
ensures that the candidate passes validation with high confidence;
$\varepsilon_{\rm cost}$ accounts for objective statistical error. The guarantee is pathwise: its performance depends on the objective
values available along the constructed interpolation path.

\paragraph{Choosing a pretrained rule $\omege_{\mathrm{pre}}(\cdot)$ and a safe reference rule $\omege_0(\cdot)$.} Regarding the pretrained rule $\omege_{\mathrm{pre}}(\cdot)$, we recommend selecting $\omege_{\mathrm{pre}}$ for strong downstream objective performance, using task-only training for example (with a feasibility heuristic if needed), but without requiring rigorous feasibility. Regarding the safe reference rule $\omege_0$, its goal is to provide a safe endpoint, and its potential conservatism is precisely what motivates our calibration framework. Importantly, the objective performance of the calibrated rule depends on the interpolation path. Even when $\omege_0$ is highly conservative, its interpolation with an objective-driven pretrained rule may contain substantially better feasible decisions. Our DKW and Gaussian calibrators explicitly select the lowest-validation-cost candidate among statistically certified candidates, with a formal pathwise optimality guarantee in Theorem~\ref{thm: validation feasibility optimality}(ii). Thus, our framework is specifically designed to exploit the objective performance of pretrained rules while avoiding unnecessary conservatism from directly adopting the safe reference. Our method does not prescribe a particular pretraining algorithm or decision-rule class, allowing practitioners to leverage expressive models such as neural networks, to get an objective-driven decision rule. Importantly, our calibration guarantees are independent of the complexity of the pretrained decision-rule class.  We have discussed the selection among multiple reference decisions in Appendix~\ref{appendix:multiple-safe-references} with empirical results in Appendix~\ref{appendix:conservatism-sensitivity}.

\paragraph{Choosing a practical calibrator.} For practical use, we recommend normalized Gaussian calibration
($\methodN$) when high-confidence feasibility guarantee is needed; it
provides a favorable balance between objective performance and empirical
feasibility in the experiments of Section~\ref{sec:experiments}. DKW
calibration ($\methodD$) is an appropriate choice when a
finite-sample, distribution-agnostic high-confidence feasibility guarantee is needed.
Conformal calibration ($\methodC$) is appropriate when expected violation
control is sufficient. It is generally less
conservative, thus often selecting a smaller safety parameter in experiments, but it only attains a weaker in-expectation guarantee than
high-confidence calibration.

\section{Numerical Experiments}\label{sec:experiments}
We evaluate our pretrain-then-calibrate framework by showing how calibration changes objective value and violation rate
across pretrained decision-rule classes, and compare with existing methods. 
The main studies use synthetic and real-world newsvendor and portfolio
data. Due to the page limitation, we provide more experimental details in Appendix~\ref{appendix:experiment-setup}, including the design of the synthetic data-generating processes (DGP) in Appendix~\ref{app:synthetic-dgp}, reference rules in Appendix~\ref{appendix:reference-rules}, and algorithmic implementation in Appendix~\ref{appendix:training-implementation}. We also report two contextual stochastic linear optimization problems, fractional-knapsack and alloy-allocation in  Appendix~\ref{appendix:additional-linear-applications}. 

\subsection{Experimental Setup}\label{sec:experimental-design}
For newsvendor, the decision is an order quantity $\omege(\bx)$ and $\bz$ is
demand. We minimize expected cost
$c_{\rm nv}(\omege,\bz)=(\omege-\bz)^++3(\bz-\omege)^+$ subject to a constraint controlling the probability of stockout (when demand exceeds the order), i.e., 
$\PP\{\bz>\omege(\bx)\}\leq.10$. For portfolio optimization, the decision is a nonnegative weight
vector summing to one. We maximize the expected return
$\EE[\omege(\bx)^\top\bz]$ subject to
$\PP\{\omege(\bx)^\top\bz<-.01\}\leq.10$.
Synthetic portfolios use total returns and real-world portfolios use returns in excess of cash.

We use linear, neural, and random-forest-weighted sample average
approximation (RF--SAA) pretrained decision-rule classes. We parameterize
linear rules through affine scores of the context and neural rules through
two-hidden-layer ReLU networks. We train both using Adam and projected dual
ascent with a smoothed empirical constraint. RF--SAA uses forest weights
to construct a conditional empirical distribution and obtain an
application-specific decision. These classes cover differentiable
parametric rules and a nonparametric forest-based rule.
All four calibrators evaluate the
same 101 path candidates, with $\lambda\in\{0,.01,\ldots,1\}$.
The nominal confidence is 95\% for $\methodD,\methodN,\methodU$;
$\methodC$ controls expected violation. 

Both objective value and violation rate are evaluated on test data.
A synthetic repetition passes when its violation rate on test data is at most
10\%. The test-pass rate summarizes these repetitions and is a finite-test
diagnostic of population feasibility. Real data studies calibrate on
earlier observations and evaluate on later test data.

\subsection{Synthetic Experiments}\label{sec:end-to-end-calibration-results}
For each application, we generate two DGPs: one is the control version with homoskedastic noise, the other is the stress version with the same context-dependent signal and context-dependent dispersion. Within each DGP, every pretrained rule uses 3,600 training observations. We draw 1,200 validation and 10,000 test observations for each of 200 repetitions per DGP.
We evaluate the performance of different validation procedures across decision rules and applications in Table~\ref{tab:synthetic-comprehensive} which aggregates the two DGPs, giving 400 repetitions per row.

\begin{table}[!htbp]
\centering
\caption{Synthetic test results: objective value / mean violation rate (\%) /
test-pass rate (\%). Lower cost is better for newsvendor; higher return (\%)
is better for portfolio. Raw denotes the pretrained rule. Bold marks the
best objective with at least 95\% passes and mean violation at most 10\%.}
\label{tab:synthetic-comprehensive}
\scriptsize
\setlength{\tabcolsep}{2.5pt}
\resizebox{\textwidth}{!}{\begin{tabular}{llccccc}
\toprule
Application & Rule class & Raw & $\methodD$ & $\methodN$ & $\methodU$ & $\methodC$ \\
\midrule
Newsvendor & Linear & 2.840 / 11.95 / 0 & 3.279 / 6.11 / 100 & 3.135 / 7.52 / 99.5 & \textbf{3.115} / 7.76 / 98.5 & 2.982 / 9.48 / 70.75 \\
 & Neural & 1.553 / 9.49 / 50 & 1.688 / 5.58 / 100 & 1.633 / 6.89 / 100 & 1.616 / 7.33 / 100 & \textbf{1.584} / 8.27 / 95.25 \\
 & RF--SAA & 1.569 / 21.47 / 0 & 2.080 / 5.91 / 100 & \textbf{1.979} / 7.23 / 100 & 1.990 / 7.05 / 100 & 1.864 / 9.21 / 77.75 \\
\addlinespace
Portfolio & Linear & \textbf{1.46} / 8.90 / 99.5 & 1.21 / 6.41 / 100 & 1.35 / 7.85 / 100 & 1.38 / 8.15 / 100 & 1.45 / 8.84 / 99.75 \\
 & Neural & 1.45 / 8.68 / 59.5 & 1.20 / 6.35 / 100 & 1.31 / 7.42 / 99.25 & \textbf{1.32} / 7.60 / 98 & 1.41 / 8.38 / 82.75 \\
 & RF--SAA & 1.56 / 12.20 / 0 & 1.05 / 6.39 / 100 & 1.15 / 7.85 / 98.5 & \textbf{1.17} / 8.04 / 97.75 & 1.33 / 9.88 / 55.5 \\
\bottomrule
\end{tabular}

}
\end{table}

\begin{figure}[!htbp]
\centering
\includegraphics[width=\textwidth]{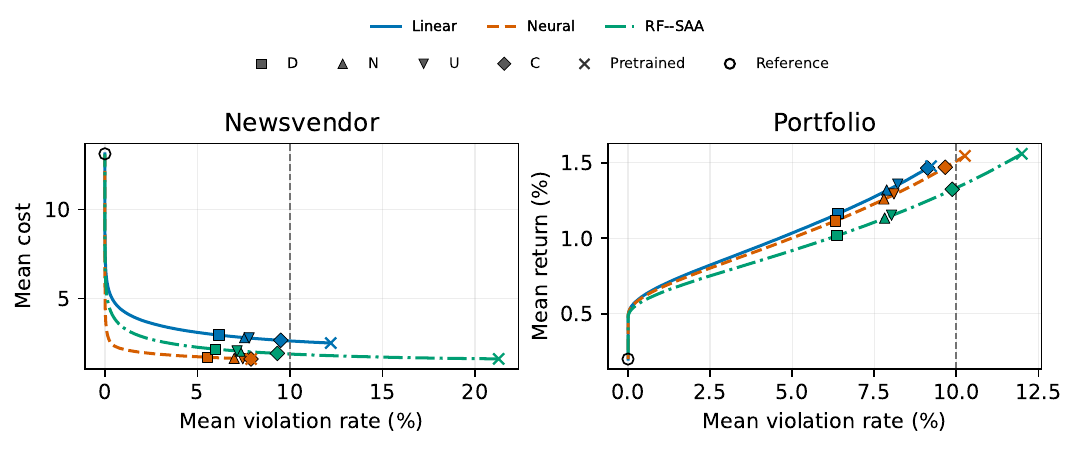}
\caption{Interpolation paths under stress DGP averaged over 200
repetitions. Colors identify pretrained decision-rule classes; markers
show pretrained and reference rules and four calibrators.
High-confidence calibrators use 95\% confidence. Dashed line is the
10\% violation target.}
\label{fig:synthetic-solution-path}
\end{figure}

The uncalibrated pretrained decision rules, although trained by smooth constraint Lagrangian, might have poor feasibility guarantees as we mention previously. DKW passes all 2,400 repetitions across applications and classes. 
Both Gaussian calibrators improve the objective over DKW in every row,
with test-pass rates of 98.5--100\% for $\methodN$ and
97.75--100\% for $\methodU$. Conformal calibration has overall pass rates
of 81.3\% for newsvendor and 79.3\% for portfolio under its
expected-violation target. Figure~\ref{fig:synthetic-solution-path} shows
how each pretrained rule determines the available optimality--feasibility
tradeoff and how calibrators choose an adjustment along its path. The detailed implementation configuration values and computational time are reported in \Cref{app:runningtime}. Here, complete calibration takes .002--.865 seconds, compared with 1.047--28.794 seconds for one pretraining run. In Appendix~\ref{appendix:conservatism-sensitivity}, we further include complete-pipeline repetitions that redraw training, validation, and
test data. The relative feasibility performance of the calibrators remains similar when pretraining variability is included.

We also extend our framework by fitting a \emph{context-dependent} safety parameter $\lambda(\bx)$ on the
validation data. It improves mean objective in all six
application--class rows, with higher mean test violation rates (still under $10\%$) and
2,392/2,400 test passes. Appendix~\ref{appendix:context-dependent-lambda}
gives the procedure and results. 

\subsection{Real Data Experiments}\label{sec:historical-applications}
The newsvendor study uses Bakery, Restaurant, and Store Item Demand (SID)
data \citep{buttler2022meta,ddnv2022repository}, with contexts available at
decision time and 28 test days after calibration. The portfolio study uses
four Fama--French panels \citep{french2024library}, with lagged factors
as contexts \citep{fama1993common}. Annual refits use 240 months of training
data and 240 disjoint months of validation data; testing spans
July 2003--December 2018.

\begin{figure}[!htbp]
\centering
\includegraphics[width=\textwidth]{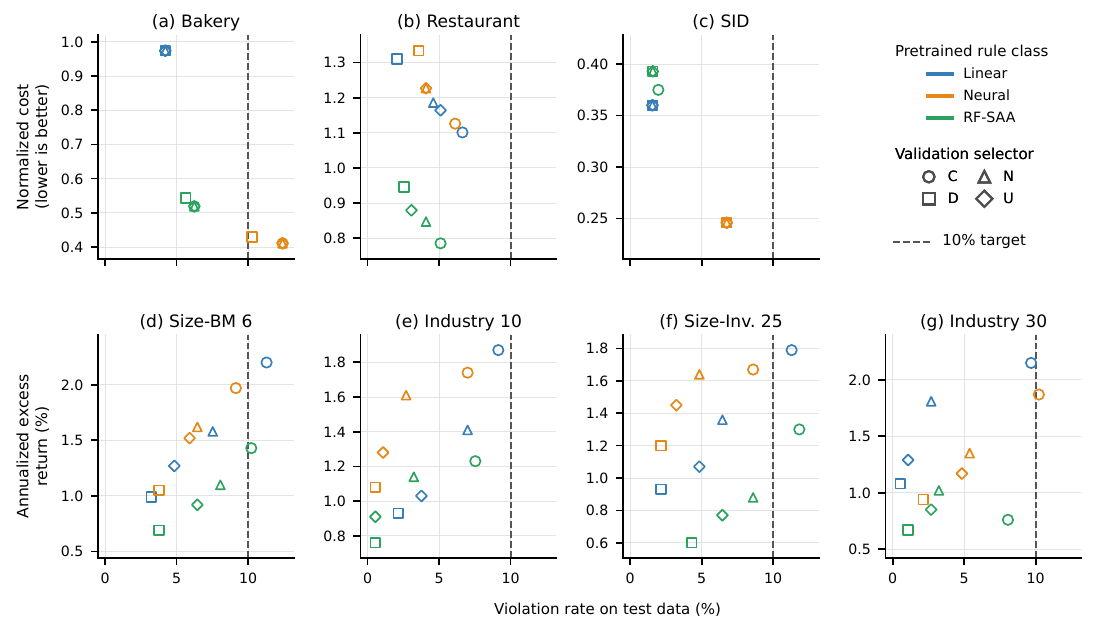}
\caption{Real data objective values and violation rates. Colors identify
pretrained decision-rule classes and marker shapes identify calibrators.
Lower cost is better in (a)--(c); higher return is better in (d)--(g).
The dashed line is the 10\% target. Superimposed hollow markers show
identical reported outcomes. The detailed values are provided in  Table~\ref{tab:historical-applications-full} of Appendix~\ref{appendix:complete-historical-results}. 
}
\label{fig:historical-applications}
\end{figure}

All calibrators meet the stockout target on Restaurant and SID
(Figure~\ref{fig:historical-applications}). Bakery neural outcomes have
10.26--12.41\% violation in the subsequent test window. In portfolio,
$\methodD,\methodN,\methodU$ meet the target in all twelve
panel--class combinations, with $\methodN$ giving the highest return
among them in every case. $\methodC$ meets the target in seven combinations.
Together with the synthetic results, these findings support $\methodN$
as a practical default; the relative performance of two
Gaussian calibrators varies across applications.

We also examine how the pretraining objective affects calibration
(Table~\ref{tab:historical-base-tuner-ablation} in Appendix~\ref{appendix:conservatism-sensitivity}). Across eight
portfolio panel--class combinations, every pretrained rule exceeds the
10\% violation target under both chance-constrained training and training
on the objective alone. DKW calibration meets the target on test data in
all eight combinations for each training objective, with mean annualized
excess returns of 1.02\% and .93\%, respectively. These findings illustrate
how the same validation procedure can be applied to rules obtained with
different training objectives.

\paragraph{Comparisons with existing methods.}\label{sec:literature-comparisons}
Table~\ref{tab:historical-literature-comparison} compares with
Conformal-Predict-Then-Optimize (CPO) \citep{patel2024conformal},
Learning Robust Optimization (LRO) \citep{wang2023learning},
Conformal Predictive Programming (CPP) \citep{zhao2024conformalpredictive},
and probability-trimming conditional DRO (Trim--DRO)
\citep{estebanperez2022trimmings,estebanperez2023opf}.
CPO and LRO learn uncertainty regions for robust decisions; CPP uses a
conformal quantile reformulation; Trim--DRO optimizes over a conditional
ambiguity set.
Our comparison uses $\methodN$ with RF--SAA for newsvendor and neural
rules for portfolio. Our method gives the lowest newsvendor cost on
Bakery and Restaurant and ties with CPO on SID at the displayed precision.
It gives the highest portfolio return on three panels; LRO gives the
highest return on Size--BM~6.
\begin{table}[!htbp]
\centering
\scriptsize
\caption{Real data baseline test results: objective value / violation rate
(\%). Objectives are normalized cost for newsvendor and annualized excess
return (\%) for portfolio. Bold marks the best objective with violation at
most 10\%; n/a records the computational limit.}
\label{tab:historical-literature-comparison}
\begin{tabular*}{\textwidth}{@{\extracolsep{\fill}}llccccc@{}}
\toprule
Application & Dataset / panel & Ours ($\methodN$) & CPO & LRO & CPP & Trim--DRO \\
\midrule
\shortstack[l]{Newsvendor\\(RF--SAA)}
 & Bakery & $\mathbf{.519}\,/\,6.24$ & $.676\,/\,3.68$ & $.887\,/\,3.95$ & $1.015\,/\,3.53$ & \textit{n/a} \\
 & Restaurant & $\mathbf{.847}\,/\,4.08$ & $.945\,/\,3.06$ & $.945\,/\,1.53$ & $1.015\,/\,7.14$ & $1.214\,/\,2.55$ \\
 & SID & $\mathbf{.393}\,/\,1.58$ & $\mathbf{.393}\,/\,4.02$ & $.483\,/\,.20$ & $.591\,/\,.16$ & \textit{n/a} \\
\addlinespace
\shortstack[l]{Portfolio\\(neural)}
 & Size--BM 6 & $1.62\,/\,6.45$ & $.00\,/\,.00$ & $\mathbf{3.19}\,/\,.00$ & $.87\,/\,2.69$ & $1.07\,/\,5.38$ \\
 & Industry 10 & $\mathbf{1.61}\,/\,2.69$ & $.00\,/\,.00$ & $-.73\,/\,1.08$ & $.96\,/\,3.23$ & $1.23\,/\,4.30$ \\
 & Size--Investment 25 & $\mathbf{1.64}\,/\,4.84$ & $.00\,/\,.00$ & $1.19\,/\,.00$ & $1.24\,/\,2.69$ & $1.26\,/\,3.23$ \\
 & Industry 30 & $\mathbf{1.35}\,/\,5.38$ & $.00\,/\,.00$ & $1.29\,/\,1.08$ & $1.14\,/\,2.69$ & $1.30\,/\,5.38$ \\
\bottomrule
\end{tabular*}

\end{table}

\paragraph{Additional applications.}
Appendix~\ref{appendix:additional-linear-applications} evaluates the framework
on contextual fractional-knapsack and alloy-allocation problems using linear
pretrained rules. We compare with SPO-RC+, a contextual stochastic linear
optimization method that combines learned coefficient and cost predictions
with a conformal uncertainty set and a downstream robust optimization problem
\citep{im2025smart}. Across the two applications and DGPs, the raw pretrained
rules have mean violation rates ranging from 17.1\% to 41.2\%, while all four calibrators reduce the mean violation rate below the 10\% target.
In fractional knapsack, the calibrated rules attain higher reward than SPO-RC+
while using more of the available violation budget. In alloy allocation,
SPO-RC+ is more conservative, whereas conformal calibration attains a lower
cost with mean violation near the target. These results illustrate how
calibration adapts the optimality-feasibility tradeoff across different decision
structures and constraint boundaries.

\FloatBarrier
\section{Conclusion}\label{sec:conclusion}
We develop a model-agnostic and easy-to-implement pretrain-then-calibrate framework that aims to enhance optimality-feasibility balance for safe contextual optimization. The framework constructs an interpolation path that links a
pretrained rule with a safe reference rule, and reduces calibration
to selecting a scalar safety parameter with validation data. Compared to existing literature, our approach bypasses the difficulty in obtaining rigorous feasibility via direct decision training, and the low dimensionality of the interpolation path makes the calibration statistically efficient.
We establish expected-violation guarantees for conformal calibration and
high-confidence feasibility and pathwise optimality guarantees for DKW and Gaussian calibrators.
We evaluate the framework across synthetic and real-world newsvendor and
portfolio problems, with additional fractional-knapsack and alloy-allocation
experiments. The results show that calibration substantially reduces
violation rates while preserving useful objective performance across
different pretrained decision-rule classes. Future work includes
context-dependent and multidimensional interpolation paths and learning reference
rules while accounting for their feasibility uncertainty.

\label{iclr:main-text-end}
\section*{AI Use Statement}
We used OpenAI Codex to provide feedback on our original research methodology and
experiment design; implement,
debug, and edit experimental code, including code used to generate synthetic
samples from author-specified data-generating processes; interpret experimental
results; prepare and revise tables and figures; and polish parts of the manuscript for organization, readability, and consistency. The authors reviewed
all AI-assisted work, verified the computational implementation and results, and rewrote the entire manuscript to ensure clarity. We take responsibility for the
final content of this work, including text, claims, code, and artifacts produced
with the aid of generative AI.

\bibliographystyle{iclr2027_conference}%
\bibliography{ref}

\newpage
\appendix

\section{Additional Related Work}\label{sec:related-work}
\paragraph{Contextual optimization methods.}
Contextual optimization methods obtain decisions from observed contexts
through prediction-and-optimization procedures or direct decision-rule
learning. Because of the focus on downstream decisions,
contextual optimization entails training and error-tolerance considerations
different from those of conventional prediction, and faces new challenges
arising from computational tractability in optimization, statistical
learning efficiency, and their interplay \citep{elmachtoub2022smart,el2019generalization}.
\citet{zhang2026padr} study piecewise-affine decision-rule empirical risk
minimization and its nonconvex, nonsmooth algorithms.
\citet{qin2025padr} optimize a piecewise-affine rule under the same
population chance-constraint formulation and analyze value and
feasible-solution approximation; \citet{babier2024contextual} study
real-time generators under context-dependent deterministic feasible regions.
We calibrate pretrained rules obtained from different learning and
optimization procedures, and provide complementary generalization results for
the empirical constrained training under the empirical chance constraint counterparts.

\paragraph{Chance-constrained optimization.} Chance-constrained models have
been applied to inventory
management \citep{charnes1958cost}, portfolio selection
\citep{agnew1969application}, supply-chain network design
\citep{li2017multisourcing}, transportation and logistics
\citep{sluijk2022chance}, facility location and emergency
service planning \citep{peng2020probabilistic},
energy-system operation and maintenance
\citep{porras2023tight},
production and capacity planning \citep{li2013optimal}, natural-resource
management \citep{lejeune2017managing}, and healthcare policy
\citep{mildebrath2023characterizing}.
Classical chance-constrained optimization selects a fixed decision before
uncertainty is realized. Scenario methods enforce constraints on sampled
realizations, while sample-average approximations replace the satisfaction
probability by its empirical counterpart
\citep{campi2018scenarioapproach,luedtke2008sample,pagnoncelli2009sample}.
Related work develops conservative convex approximations, mixed-integer
formulations, and smooth sample-based approximations to address the
statistical and computational difficulties of chance constraints
\citep{nemirovski2006convex,luedtke2010integer,pena2020solving,
kucukyavuz2022chance}. However, these methods do not use observed contextual
information and produce a single decision to be applied across all
contexts. Contextual chance-constrained optimization instead estimates the
conditional distribution of uncertainty from context-weighted observations
and solves a context-specific problem \citep{rahimian2023contextual}, but
generally requires resolving a constrained optimization problem whenever a
new context is queried. We instead learn a decision rule that maps
contexts directly to decisions and calibrate it along a one-dimensional
interpolation path using validation data. Once calibrated, the same
rule can be deployed across new contexts without resolving a
chance-constrained program, while providing finite-sample feasibility
control and retaining the objective performance of the pretrained rule.

\paragraph{Robust, distributionally robust, and conformal optimization.}
Robust and distributionally robust approaches protect an uncertainty set
or ambiguity model \citep{hong2021learning,estebanperez2022trimmings,
iyengar2023hedging,wang2025contextual}. In contextual optimization,
enforcing the constraint over a contextual uncertainty set transfers its
coverage guarantee to the decision. The set's shape and size influence
objective performance and the resulting optimization problem.
Decision-focused set learning \citep{wang2023learning} incorporates
the downstream objective into set construction.
Conformal contextual robust optimization, conformal predictive
programming, and conformal robustness control calibrate related objects
while retaining a robust or reformulated downstream problem
\citep{patel2024conformal,zhao2024conformalpredictive,hu2026conformal}.
\citet{im2025smart} pair contextual uncertainty sets for uncertain
constraints with decision-focused training of cost predictors, including
a truncation-and-reweighting variant. \citet{zhou2026inverse} study the
miscoverage--regret tradeoff along robust policies indexed by nested
uncertainty sets and use an independent data split to recertify a selected robustness
level. Their candidate policies require downstream robust solves.
We construct candidates by interpolating a pretrained rule and a reference
rule, and calibrate their constraint violations directly. 

\paragraph{Constrained learning.}
Constrained learning studies population requirements through empirical
Lagrangians and probably approximately correct (PAC) generalization
\citep{fioretto2020lagrangian,chamon2020probably}. Projection, repair, and
feasible architectures enforce deterministic constraints for each input by
construction \citep{liang2024homeomorphic,constante2025enforcing,
schneider2026soft,chu2026snarenet}. Our chance constraint permits an $\alpha$
failure rate, and validation of operational failures determines the
adjustment toward the reference rule.

\section{Training-Stage Generalization}
\label{appendix: training generalization}

\subsection{Empirical Constrained Training and Generalization}
\label{sec:training-generalization}
We provide additional generalization results in this appendix. Assume that the data pairs in
$\cD_n$ are i.i.d. In addition to the standing assumptions in the
main text, we impose the following reference-closure condition on the
decision-rule class. \begin{assumption}[Reference closure of the decision-rule class]
\label{ass:reference-closure}
The safe reference rule satisfies \(w_0 \in \mathcal H\), and
\(\mathcal H\) is star-shaped with respect to \(\omege_0\). That is, for every
\(\omege \in \mathcal H\) and every \(\lambda \in [0,1]\),
\(
(1-\lambda)\omege + \lambda \omege_0 \in \mathcal H.
\)
\end{assumption} 
Assumption~\ref{ass:reference-closure} ensures that the reference rule is
feasible for the empirical program and that interpolation toward the
reference rule remains within \(\mathcal H\).
We can obtain the pretrained empirical constrained decision rule $\omege^\pre$ by solving the empirical counterpart of
\eqref{eq: e2e so}. That is:
\begin{align}
\label{eq: e2e saa}
\begin{split}
    \min_{\omege\rbr{\cdot}\in\cH}\quad&\frac{1}{n}\sum_{i=1}^nc\rbr{\omege\rbr{\bx_i},\bz_i}\\
    \st\quad&\frac{1}{n}\sum_{i=1}^n\one\cbr{g\rbr{\omege\rbr{\bx_i},\bz_i}\leq0}\geq 1-\alpha+t.
\end{split}
\end{align}

The tightening margin $t\in[0,\alpha]$ accounts for statistical error
in estimating the safety probability over $\cH$. Under Assumption~\ref{ass:reference-closure}, the reference rule makes the
empirical feasible set nonempty.

We study the statistical consequences of solving the empirical program
\eqref{eq: e2e saa}. Empirical feasibility with an appropriate tightening margin
provides population feasibility. A small optimization gap further yields a
population cost guarantee. The result is conditional on these properties of
the training output: the optimization tolerance records how accurately
training solves the constrained problem.
For a decision rule $\omege\in\cH$, write
$R(\omege):=\PP\{g(\omege(\bx),\bz)\leq0\}$ for its safety probability and
$C(\omege):=\EE[c(\omege(\bx),\bz)]$ for its expected cost.
Their empirical counterparts are
$R_n(\omege):=n^{-1}\sum_{i=1}^n\one\{g(\omege(\bx_i),\bz_i)\leq0\}$ and
$C_n(\omege):=n^{-1}\sum_{i=1}^n c(\omege(\bx_i),\bz_i)$.
To relate these empirical quantities to their population counterparts uniformly
over $\cH$, we control the complexity of the decision-rule class through its
metric entropy.
\begin{definition}[Finite metric entropy]\label{def: finite entropy class}
For decision rules $\omege,\widetilde\omege\in\cH$, set $\nbr{\omege-\widetilde\omege}_\infty
:=\sup_{\bx\in\cX}
\nbr{\omege\rbr{\bx}-\widetilde\omege\rbr{\bx}}_2$.
The class $\cH$ has \emph{finite metric entropy} if its internal covering
number $\cN\rbr{\varepsilon,\cH,\nbr{\cdot}_\infty}$ is finite for every
$\varepsilon>0$. 
\end{definition}

We impose Lipschitz regularity on the constraint and cost, a local probability
regularity condition at the constraint boundary, and boundedness of the cost.

\begin{assumption}[Constraint regularity]\label{assumption: regularity g}
$g\rbr{\cdot,\bz}$ is $L_w^g$-uniformly Lipschitz for some $L_w^g>0$.
\end{assumption}

\begin{assumption}[Cost function regularity]\label{assumption: Lipschitz c}
There exist $L_w^c,B_c>0$ such that $c\rbr{\cdot,\bz}$ is
$L_w^c$-Lipschitz and $\abr{c\rbr{\omege,\bz}}\leq B_c$ for every $\omege$
and $\bz$.
\end{assumption}
For affine or piecewise-affine constraint and cost functions whose
coefficients are bounded on the support of $\bz$, a bounded decision set
$\Omega$ provides finite constants in
Assumptions~\ref{assumption: regularity g}
and~\ref{assumption: Lipschitz c}.

\begin{assumption}[Boundary-mass regularity]\label{assumption: upper boundary mass}
There exist $\bar d<\infty$ and $r_{\rm loc}>0$ such that
$\max\bigl\{
\PP\rbr{-r<g\rbr{\omege\rbr{\bx},\bz}\leq0},
\PP\rbr{0<g\rbr{\omege\rbr{\bx},\bz}\leq r}
\bigr\}\leq \bar d r$ for $\omege\in\cH$ and
$r\in\sbr{0,r_{\rm loc}}$.
\end{assumption}

Under these conditions, for $\delta\in\rbr{0,1}$, we define deviation radii for the safety probability and cost
\begin{align*}
\displaystyle
\phi\rbr{n,\cH,\delta}&:=\inf_{0<\varepsilon\leq r_{\rm loc}/(2L_w^g)}
\cbr{2\bar dL_w^g\varepsilon+
\sqrt{\frac{\log\rbr{2\cN\rbr{\varepsilon,\cH,\nbr{\cdot}_\infty}/\delta}}{2n}}},\\
\psi\rbr{n,\cH,\delta}&:=\inf_{\varepsilon>0}
\cbr{2L_w^c\varepsilon+2B_c
\sqrt{\frac{\log\rbr{2\cN\rbr{\varepsilon,\cH,\nbr{\cdot}_\infty}/\delta}}{2n}}}.
\end{align*}

For $a\in\sbr{0,1}$, define the population value
$V\rbr{a}:=\inf_{\omege\in\cH:\,R\rbr{\omege}\geq1-a}C\rbr{\omege}$.
The value is $+\infty$ if the feasible set is empty. Under Assumption~\ref{ass:reference-closure} and the bounded-cost part of Assumption
\ref{assumption: Lipschitz c}, it is finite for every $a\in\sbr{0,1}$.

For a margin $r_n\in\sbr{0,\alpha}$ and tolerance
$\zeta_n\geq0$, a rule $\widehat\omege\in\cH$ is \emph{$\zeta_n$-optimal at margin $r_n$} if
\begin{align}
\label{eq: approximate empirical solution}
R_n\rbr{\widehat\omege}\geq1-\alpha+r_n,\qquad
C_n\rbr{\widehat\omege}
\leq
\inf_{\substack{\omege\in\cH:\\
R_n\rbr{\omege}\geq1-\alpha+r_n}}
C_n\rbr{\omege}+\zeta_n.
\end{align}
The reference rule makes the empirical feasible set nonempty. 
The basic optimality guarantee compares the learned rule with the population optimum
under a slightly stricter chance constraint. To measure excess cost
relative to the original target $V\rbr{\alpha}$, we use the following stability
condition.
\begin{assumption}[Local value stability]\label{assumption: value stability}
Assume
$V\rbr{\alpha-t}\leq V\rbr{\alpha}+K_Vt$ for every
$t\in\sbr{0,\bar t_V}$ for some $K_V<\infty$ and $\bar t_V\in\left(0,\alpha\right]$.
\end{assumption}
Appendix
\ref{appendix: value stability} gives a transparent sufficient condition based
on a strictly feasible decision rule.

\begin{theorem}[Training with an explicit feasibility margin]
\label{thm: joint feasibility optimality metric entropy}
Suppose $\cH$ satisfies Definition \ref{def: finite entropy class} and Assumptions
\ref{assumption: regularity g}, \ref{assumption: Lipschitz c}, and
\ref{assumption: upper boundary mass} hold. Fix a tolerance
$\zeta_n\geq0$. Let
$\delta_1,\delta_2\in\rbr{0,1}$ satisfy $\delta_1+\delta_2<1$ and write $r_n:=\phi\rbr{n,\cH,\delta_1}, s_n:=\psi\rbr{n,\cH,\delta_2}$.
If $r_n\leq\alpha$, set the tightening margin in the empirical program
\eqref{eq: e2e saa} to
$t=r_n$, and let $\widehat\omege$ be any rule that is
$\zeta_n$-optimal in the sense of
\eqref{eq: approximate empirical solution}. Then
\begin{equation*}
\PP_{\cD_n}\rbr{R\rbr{\widehat\omege}\geq1-\alpha}\geq1-\delta_1.
\end{equation*}
If, in addition, Assumption \ref{assumption: value stability} holds and
$2r_n\leq\bar t_V$, then
\begin{align*}
\PP_{\cD_n}\rbr{C\rbr{\widehat\omege}-V\rbr{\alpha}
\leq2K_Vr_n+2s_n+\zeta_n}
\geq1-\delta_1-\delta_2.
\end{align*}
\end{theorem}

Theorem~\ref{thm: joint feasibility optimality metric entropy} separates
statistical errors through $r_n$ and $s_n$ from optimization error through
$\zeta_n$. Empirical feasibility at margin $r_n$ suffices for its feasibility
conclusion; the small optimization gap is needed for near-optimality.
When training meets these conditions with useful bounds, it already provides
the desired population guarantees. Establishing a small gap for an expressive rule class can be difficult, and the uniform statistical margin may be large.
Section~\ref{sec:scalar-tuning} gives calibration guarantees that condition
on the trained candidates and use validation data to determine the safety
adjustment. 
In the following, we provide the proof of \Cref{thm: joint feasibility optimality metric entropy} in Appendices~\ref{appendix:uniform-deviation-proofs} and~\ref{appendix:joint-guarantee-proofs}, examples that satisfy these assumptions in Appendices~\ref{appendix: metric entropy examples} and~\ref{appendix: value stability}. Furthermore, we provide a VC/Rademacher extension for classes such as trees with continuously varying splits that generalizes the definition of metric entropy in Appendix~\ref{appendix: vc guarantees}.

\subsection{Uniform-Deviation Results}\label{appendix:uniform-deviation-proofs}

\begin{lemma}[Uniform deviations in safety probability and cost]
\label{thm: uniform deviations finite metric entropy}
\label{thm: uniform convergence of violation probability: finite metric entropy}
\label{thm: uniform convergence of cost function: finite metric entropy}
Suppose $\cH$ satisfies Definition \ref{def: finite entropy class}. For every
$\delta\in\rbr{0,1}$, the following statements hold.
\begin{enumerate}[label=(\roman*),leftmargin=*]
    \item Under Assumptions \ref{assumption: regularity g} and
    \ref{assumption: upper boundary mass}, with probability at least
    $1-\delta$,
    \begin{align*}
    \sup_{\omege\in\cH}\abr{R_n\rbr{\omege}-R\rbr{\omege}}
    \leq\phi\rbr{n,\cH,\delta}.
    \end{align*}
    \item Under Assumption \ref{assumption: Lipschitz c}, with probability at
    least $1-\delta$,
    \begin{align*}
    \sup_{\omege\in\cH}\abr{C_n\rbr{\omege}-C\rbr{\omege}}
    \leq\psi\rbr{n,\cH,\delta}.
    \end{align*}
\end{enumerate}
\end{lemma}

\begin{proof}
\emph{(i) Safety probability.} Fix $0<\varepsilon\leq r_{\rm loc}/(2L_w^g)$ and let $\cH_\varepsilon$ be an $\varepsilon$-net of cardinality $\cN\rbr{\varepsilon,\cH,\nbr{\cdot}_\infty}$. Write $G_{\omege}:=g\rbr{\omege\rbr{\bx},\bz}$ and let $\PP_n$ denote empirical probability. Set
\begin{align*}
\eta_\varepsilon:=\sqrt{\frac{\log\rbr{2\cN\rbr{\varepsilon,\cH,\nbr{\cdot}_\infty}/\delta}}{2n}}.
\end{align*}
One-sided Hoeffding inequalities and a union bound over the two relevant thresholds for each net rule give, with probability at least $1-\delta$, simultaneously for every $\omege^{\rm net}\in\cH_\varepsilon$,
\begin{align*}
\PP_n\rbr{G_{\omege^{\rm net}}\leq L_w^g\varepsilon}
&\leq\PP\rbr{G_{\omege^{\rm net}}\leq L_w^g\varepsilon}+\eta_\varepsilon,\\
\PP_n\rbr{G_{\omege^{\rm net}}\leq-L_w^g\varepsilon}
&\geq\PP\rbr{G_{\omege^{\rm net}}\leq-L_w^g\varepsilon}-\eta_\varepsilon.
\end{align*}
On this event, fix any $\omege\in\cH$ and choose $\omege^{\rm net}\in\cH_\varepsilon$ with $\nbr{\omege-\omege^{\rm net}}_\infty\leq\varepsilon$. Lipschitz continuity gives $|G_{\omege}-G_{\omege^{\rm net}}|\leq L_w^g\varepsilon$ almost surely. Applying the positive and negative threshold inequalities, respectively, and then the boundary-mass condition gives
\begin{align*}
\abr{R_n\rbr{\omege}-R\rbr{\omege}}
\leq 2\bar dL_w^g\varepsilon+\eta_\varepsilon.
\end{align*}
Taking the supremum over $\omege$ proves the bound for every fixed $\varepsilon$. Finally, take a sequence of these bounds decreasing to their infimum and use continuity of probability for the associated decreasing events.

\emph{(ii) Cost.} Let $\cH_{\varepsilon}$ be an $\varepsilon$-net of cardinality $\cN\rbr{\varepsilon,\cH,\nbr{\cdot}_\infty}$. For each $\omege\in\cH$, choose $\omege^{\rm net}\in\cH_{\varepsilon}$ with $\nbr{\omege-\omege^{\rm net}}_\infty\leq\varepsilon$. The cost Lipschitz assumption gives
\begin{align*}
\abr{C_n\rbr{\omege}-C\rbr{\omege}}
&\leq 2L_w^c\varepsilon
+\abr{C_n\rbr{\omege^{\rm net}}-C\rbr{\omege^{\rm net}}}.
\end{align*}
Hoeffding's inequality and a union bound imply, with probability at least $1-\delta$,
\begin{align*}
\sup_{\omege^{\rm net}\in\cH_{\varepsilon}}
\abr{C_n\rbr{\omege^{\rm net}}-C\rbr{\omege^{\rm net}}}
\leq 2B_c\sqrt{\frac{\log\rbr{2\cN\rbr{\varepsilon,\cH,\nbr{\cdot}_\infty}/\delta}}{2n}}.
\end{align*}
Taking the supremum over $\omege$ and then passing to a sequence of bounds decreasing to their infimum proves the result.
\end{proof}

\subsection{Oracle Reduction}\label{appendix:joint-guarantee-proofs}

\begin{lemma}[Oracle reduction from uniform deviations]
\label{thm: joint generic deviations}
Fix $r_n,s_n,\zeta_n\geq0$, let
$\delta_1,\delta_2\in\rbr{0,1}$ satisfy $\delta_1+\delta_2<1$, and suppose
\begin{align*}
\PP\rbr{\sup_{\omege\in\cH}
\abr{R_n\rbr{\omege}-R\rbr{\omege}}\leq r_n}\geq1-\delta_1,\qquad
\PP\rbr{\sup_{\omege\in\cH}
\abr{C_n\rbr{\omege}-C\rbr{\omege}}\leq s_n}\geq1-\delta_2.
\end{align*}
Assume $2r_n\leq\alpha$. Every rule $\widehat\omege$ that is
$\zeta_n$-optimal at margin $r_n$ satisfies
\begin{align*}
\PP_{\cD_n}\rbr{R\rbr{\widehat\omege}\geq1-\alpha}
\geq1-\delta_1,\qquad
\PP_{\cD_n}\rbr{C\rbr{\widehat\omege}
\leq V\rbr{\alpha-2r_n}+2s_n+\zeta_n}
\geq1-\delta_1-\delta_2.
\end{align*}
\end{lemma}

\begin{proof}[Proof of Lemma~\ref{thm: joint generic deviations}]
Let $\cE_R$ and $\cE_C$ denote the two displayed deviation events. On
$\cE_R$, empirical feasibility of $\widehat\omege$ implies
\begin{align*}
    R\rbr{\widehat\omege}
    \geq R_n\rbr{\widehat\omege}-r_n
\geq1-\alpha.
\end{align*}
Moreover, every $\omege\in\cH$ with
$R\rbr{\omege}\geq1-\alpha+2r_n$ satisfies
\begin{align*}
R_n\rbr{\omege}\geq R\rbr{\omege}-r_n\geq1-\alpha+r_n
\end{align*}
on $\cE_R$, so it is feasible for the empirical program \eqref{eq: e2e saa}. Hence, on $\cE_R\cap\cE_C$, empirical optimality and two applications of the cost deviation give
\begin{align*}
C\rbr{\widehat\omege}
\leq C_n\rbr{\widehat\omege}+s_n
\leq\inf_{\substack{\omege\in\cH:\,
R\rbr{\omege}\geq1-\alpha+2r_n}}
C_n\rbr{\omege}+s_n+\zeta_n
\leq V\rbr{\alpha-2r_n}+2s_n+\zeta_n.
\end{align*}
The last inequality follows from the uniform bound
$C_n(\omege)\leq C(\omege)+s_n$ by taking the infimum over all
$\omege\in\cH$ satisfying $R(\omege)\geq 1-\alpha+2r_n$,
regardless of whether the infimum is attained. Finally,
$\PP\rbr{\cE_R}\geq1-\delta_1$, and the union bound gives
$\PP\rbr{\cE_R\cap\cE_C}\geq1-\delta_1-\delta_2$.
\end{proof}

\begin{proof}[Proof of Theorem~\ref{thm: joint feasibility optimality metric entropy}]
Parts (i)--(ii) of Lemma~\ref{thm: uniform deviations finite metric entropy}
verify the two deviation hypotheses of
Lemma~\ref{thm: joint generic deviations} with
\begin{align*}
r_n=\phi\rbr{n,\cH,\delta_1},
\qquad
s_n=\psi\rbr{n,\cH,\delta_2}.
\end{align*}
On the safety-probability deviation event,
$R\rbr{\widehat\omege}\geq R_n\rbr{\widehat\omege}-r_n\geq1-\alpha$,
which proves feasibility when $r_n\leq\alpha$. Under Assumption
\ref{assumption: value stability}, the lemma's cost bound and its defining
inequality at $t=2r_n$ give the stated excess-cost bound.
\end{proof}

\subsection{Metric Entropy Examples}\label{appendix: metric entropy examples}
The examples below verify the uniform-norm entropy condition for finite,
parametric, and smooth rule classes, and show why hard-split trees require the
VC route. As in Definition \ref{def: finite entropy class}, covering centers
belong to the class being covered.

\begin{example}[Finite classes]
If $|\cH|=M<\infty$, then the class itself is an $\varepsilon$-net for every
$\varepsilon>0$, and $    \log \cN\rbr{\varepsilon,\cH,\nbr{\cdot}_\infty}\leq \log M$.
\end{example}

For bounded finite-dimensional parameterizations, the following result transfers
a parameter-space cover to the rule class. It applies directly to vector-valued
rules under the uniform Euclidean norm.
\begin{prop}[Parameter-to-function entropy transfer]
\label{prop: parameter entropy transfer}
Let $\Theta\subseteq\RR^P$ be contained in the Euclidean ball of radius $B$, and let
$\cH=\cbr{\omege_\thete:\thete\in\Theta}$. Suppose, for some $L_\Theta>0$,
\begin{align*}
    \nbr{\omege_\thete-\omege_{\thete'}}_\infty
    \leq L_\Theta\nbr{\thete-\thete'}_2
    \qquad\text{for every }\thete,\thete'\in\Theta.
\end{align*}
Then, for every $\varepsilon>0$,
\begin{align*}
    \log\cN\rbr{\varepsilon,\cH,\nbr{\cdot}_\infty}
    \leq P\log\rbr{1+\frac{2BL_\Theta}{\varepsilon}}.
\end{align*}
\end{prop}
\begin{proof}
Let $\Theta_0\subseteq\Theta$ be an $\varepsilon/L_\Theta$-net. Its image
$\cbr{\omege_\thete:\thete\in\Theta_0}\subseteq\cH$ is an $\varepsilon$-net by the
displayed Lipschitz condition. A maximal
$r$-separated subset of $\Theta$, with $r=\varepsilon/L_\Theta$, is an $r$-net. The
Euclidean balls of radius $r/2$ around its points are disjoint and lie in the ball of
radius $B+r/2$. Comparing volumes bounds its cardinality by
$\rbr{1+2B/r}^P$. Taking logarithms gives the result.
\end{proof}

\begin{example}[Linear, generalized linear, and basis rules]
If $\sup_{\bx\in\cX}\nbr{\bx}_2\leq B_x$ and $\nbr{\thete}_2\leq B$, the
linear rule $\omege_\thete\rbr{\bx}=\thete^\top\bx$ has $L_\Theta=B_x$.
With an $L_\sigma$-Lipschitz scalar link, the rule
$\omege_\thete\rbr{\bx}=\sigma\rbr{\thete^\top\bx}$ has
$L_\Theta=L_\sigma B_x$.

For basis rules, let $\Phi\rbr{\bx}=\rbr{\phi_1\rbr{\bx},\ldots,\phi_D\rbr{\bx}}$
satisfy $\sup_{\bx\in\cX}\nbr{\Phi\rbr{\bx}}_2\leq B_\Phi$. The class
$\omege_a\rbr{\bx}=a^\top\Phi\rbr{\bx}$ with $\nbr{a}_2\leq B$ has
$L_\Theta=B_\Phi$ and $P=D$. This includes polynomial bases, a fixed collection
of random contexts, and spline bases with fixed knots. In each case,
Cauchy--Schwarz verifies the Lipschitz condition of Proposition
\ref{prop: parameter entropy transfer}.
\end{example}

\begin{example}[Bounded neural networks with a fixed architecture]
Consider a fixed feedforward architecture with parameter vector
$\thete\in\Theta\subseteq\RR^P$. Assume that $\cX$ is bounded, every activation is
Lipschitz, and every weight matrix and bias is restricted to a bounded set. Then there is
a finite architecture-dependent constant $L_{\rm net}$ such that
\begin{align}
\label{eq: fixed network parameter lipschitz}
    \nbr{\omege_\thete-\omege_{\thete'}}_\infty
    \leq L_{\rm net}\nbr{\thete-\thete'}_2.
\end{align}
Consequently, if $\Theta$ is contained in a radius-$B$ ball, then
\begin{align*}
    \log\cN\rbr{\varepsilon,\cH,\nbr{\cdot}_\infty}
    \leq P\log\rbr{1+\frac{2B L_{\rm net}}{\varepsilon}}.
\end{align*}
This statement covers, for example, a fixed ReLU, sigmoid, or $\tanh$ architecture. It
does not assert a dimension-free bound: the parameter count $P$ and
$L_{\rm net}$ may both grow when the architecture grows.

To verify \eqref{eq: fixed network parameter lipschitz}, write a layer as
$h_\ell=\sigma_\ell\rbr{W_\ell h_{\ell-1}+b_\ell}$. Bounded inputs and parameters give
a uniform bound $M_\ell$ on $\nbr{h_\ell}$ by induction. If the activation at layer
$\ell$ has Lipschitz constant $L_\ell$ and $\nbr{W_\ell}\leq S_\ell$, then
\begin{align*}
\nbr{h_\ell^\thete-h_\ell^{\thete'}}
\leq L_\ell\cbr{
S_\ell\nbr{h_{\ell-1}^\thete-h_{\ell-1}^{\thete'}}
+M_{\ell-1}\nbr{W_\ell-W_\ell'}
+\nbr{b_\ell-b_\ell'}}.
\end{align*}
Iterating this finite recursion proves \eqref{eq: fixed network parameter lipschitz}, and
Proposition \ref{prop: parameter entropy transfer} completes the entropy calculation.
\end{example}

\begin{example}[H\"older balls]
Let $\cX=[0,1]^d$, fix $s>0$, and set $    r:=\lceil s\rceil-1,\ \gamma:=s-r\in\left(0,1\right]$.
This convention is important at integer smoothness: when $s=m\in\mathbb N$, it requires
derivatives of order $m-1$ to be Lipschitz. For $L>0$, define
\begin{align*}
\cH^s\rbr{L}:=\Bigg\{f:[0,1]^d\to\RR:\
\max_{|\nu|\leq r}\nbr{D^\nu f}_\infty+\max_{|\nu|=r}\sup_{\bx\neq\bx'}
\frac{\abr{D^\nu f\rbr{\bx}-D^\nu f\rbr{\bx'}}}
{\nbr{\bx-\bx'}_2^\gamma}\leq L\Bigg\}.
\end{align*}
There is a constant $C_{d,s}<\infty$, depending only on $d$ and $s$, such that, for
$0<\varepsilon\leq L$,
\begin{align}
\label{eq: holder entropy upper}
    \log\cN\rbr{\varepsilon,\cH^s\rbr{L},\nbr{\cdot}_\infty}
    \leq C_{d,s}\rbr{\frac{L}{\varepsilon}}^{d/s}.
\end{align}
The bound \eqref{eq: holder entropy upper} is the standard uniform-norm entropy
estimate for H\"older balls; see Theorem~2.7.1 of
\citet{vanderVaartWellner1996}. If the covering centers in that result lie
outside $\cH^s\rbr{L}$, apply it at radius $\varepsilon/2$ and replace each
nonempty covering ball by one member of the class. This gives an internal
$\varepsilon$-cover with the same entropy order.
\end{example}

\begin{example}[Hard-split trees: infinite uniform-norm entropy]
Finite VC dimension does not imply finite uniform-norm entropy. The
one-dimensional stump class
$\cT:=\cbr{f_t\rbr{x}=\one\cbr{x\leq t}:t\in[0,1]}$ has VC dimension one,
but $\nbr{f_s-f_t}_\infty=1$ whenever $s\neq t$. Thus $\cT$ contains an
uncountable $1$-separated subset, and
$\cN\rbr{\varepsilon,\cT,\nbr{\cdot}_\infty}=\infty$ for every
$\varepsilon<1/2$.
Any tree class containing these stumps inherits the obstruction.
Accordingly, a tree with continuously varying hard thresholds is outside the metric-entropy
argument used in the main text unless its thresholds are discretized or its splits are
smoothed; the VC analysis later in the appendix is the appropriate alternative for hard
trees.
\end{example}

\subsection{Verifying Local Value Stability}
\label{appendix: value stability}
Assumption \ref{assumption: value stability} is the only value-sensitivity
condition used by the main generalization theorem. The following proposition
gives a sufficient condition tailored to the same convex interpolation used by
our interpolation path. It requires that the infimum $V\rbr{\alpha}$ is attained
by some $\omege^\ast\in\cH$; write
$G^\ast:=g\rbr{\omege^\ast\rbr{\bx},\bz}$.

\begin{prop}[Local value stability from a strictly feasible reference rule]
\label{prop: strict safe anchor value stability}
Suppose Assumptions  \ref{assumption: convexity g}, \ref{ass:reference-closure}, \ref{assumption: Lipschitz c} hold,
and the reference rule has a
strict margin:
\begin{align*}
g\rbr{\omege_0\rbr{\bx},\bz}
\leq-\xi_0
\qquad\text{almost surely}
\end{align*}
for some $\xi_0>0$. Assume
$D_0:=\nbr{\omege_0-\omege^\ast}_\infty<\infty$ and, for some
$\kappa,\bar r>0$,
\begin{align*}
\PP\rbr{0<G^\ast\leq r}\geq\kappa r
\qquad\text{for }r\in\sbr{0,\bar r}.
\end{align*}
Then, for $0\leq t\leq\min\cbr{\alpha,\kappa\bar r}$,
\begin{align*}
V\rbr{\alpha-t}-V\rbr{\alpha}
\leq L_w^cD_0\frac{t}{\kappa\xi_0+t}
\leq\frac{L_w^cD_0}{\kappa\xi_0}t.
\end{align*}
Thus Assumption \ref{assumption: value stability} holds with
$K_V=L_w^cD_0/(\kappa\xi_0)$ and
$\bar t_V=\min\cbr{\alpha,\kappa\bar r}$.
\end{prop}
\begin{proof}
For $\lambda\in\sbr{0,1}$, let
$\omege_\lambda=(1-\lambda)\omege^\ast+\lambda\omege_0$. By Assumption~\ref{ass:reference-closure}, \(\omege_\lambda\in\mathcal H\). Convexity gives
\begin{align*}
g\rbr{\omege_\lambda\rbr{\bx},\bz}
\leq(1-\lambda)G^\ast-\lambda\xi_0.
\end{align*}
Choose $\lambda=t/(\kappa\xi_0+t)$, so that
$\lambda\xi_0/(1-\lambda)=t/\kappa$. The boundary-mass condition then gives
$R\rbr{\omege_\lambda}\geq1-\alpha+t$, while Lipschitz continuity of the cost gives
$C\rbr{\omege_\lambda}\leq V\rbr{\alpha}+L_w^cD_0\lambda$. Combining the two displays proves
the result.
\end{proof}

Convexity is only one part of the proposition. Affine constraints and maxima
of affine constraints are convex and therefore meet that part automatically,
but the conclusion also requires a strict feasibility margin for the reference rule, closure of
$\cH$ under the interpolation, finite $D_0$, and positive probability mass
immediately above the active boundary. The last condition holds, for example,
when $G^\ast$ has a density bounded below by a positive constant on
$\sbr{0,\bar r}$.

\subsection{VC/Rademacher Feasibility and Optimality Guarantees}\label{appendix: vc guarantees}

The VC/Rademacher route controls the scalar satisfaction and cost classes induced
by decision rules. The tree calculations below verify the satisfaction-class
complexity for hard-split trees; the excess-cost conclusion additionally requires
control of the composed cost Rademacher complexity.

Let $\bU:=\rbr{\bx,\bz}$, and write
$\PP f:=\EE\sbr{f\rbr{\bU}}$ and
$\PP_n f:=n^{-1}\sum_{i=1}^n f\rbr{\bU_i}$. Define
\begin{align*}
\cC_\cH:=\cbr{\bU\mapsto c\rbr{\omege\rbr{\bx},\bz}:\omege\in\cH},\qquad
\cG_\cH:=\cbr{\bU\mapsto\one\cbr{g\rbr{\omege\rbr{\bx},\bz}\leq0}:\omege\in\cH}.
\end{align*}
For a scalar class $\cF$, define its expected absolute Rademacher complexity by
\begin{align*}
\mathfrak R_n\rbr{\cF}
:=\EE_{\bU_1^n,\sigma_1^n}\sbr{
\sup_{f\in\cF}\abr{\frac{1}{n}\sum_{i=1}^n\sigma_i f\rbr{\bU_i}}},
\end{align*}
where the $\sigma_i$ are independent Rademacher variables.

\begin{lemma}[Rademacher cost deviation]\label{lemma: uniform convergence of cost function: vc class}
Under Assumption \ref{assumption: Lipschitz c}, for every $\delta\in\rbr{0,1}$, with probability at least $1-\delta$,
\begin{align*}
\sup_{\omege\in\cH}\abr{C_n\rbr{\omege}-C\rbr{\omege}}
\leq\psi_{\rm Rad}\rbr{n,\cC_\cH,\delta}
:=2\mathfrak R_n\rbr{\cC_\cH}+2B_c\sqrt{\frac{\log\rbr{2/\delta}}{2n}}.
\end{align*}
\end{lemma}
\begin{proof}
The symmetrization inequality gives
\begin{align*}
\EE\sbr{\sup_{f\in\cC_\cH}\abr{\PP_nf-\PP f}}
\leq2\mathfrak R_n\rbr{\cC_\cH}.
\end{align*}
Changing one observation changes the supremum by at most $2B_c/n$. McDiarmid's inequality therefore bounds its deviation above the mean by $2B_c\sqrt{\log\rbr{2/\delta}/(2n)}$ with probability at least $1-\delta$. Combining the two displays proves the result.
\end{proof}

\begin{lemma}[VC convergence of safety probability]\label{lemma: uniform convergence of violation probability: vc subgraph}
Suppose $\cG_\cH$ has VC dimension $v_g<\infty$. There is a universal constant $K_{\rm VC}>0$ such that, for every $\delta\in\rbr{0,1}$, with probability at least $1-\delta$,
\begin{align*}
\sup_{\omege\in\cH}\abr{R_n\rbr{\omege}-R\rbr{\omege}}
\leq\phi_{\rm VC}\rbr{n,v_g,\delta}
:=K_{\rm VC}\sqrt{\frac{v_g\vee1}{n}}+2\sqrt{\frac{\log\rbr{2/\delta}}{2n}}.
\end{align*}
\end{lemma}
\begin{proof}
Applying the symmetrization and bounded-difference argument from Lemma \ref{lemma: uniform convergence of cost function: vc class} to the binary class $\cG_\cH$ yields
\begin{align*}
\sup_{h\in\cG_\cH}\abr{\PP_nh-\PP h}
\leq2\mathfrak R_n\rbr{\cG_\cH}+2\sqrt{\frac{\log\rbr{2/\delta}}{2n}}.
\end{align*}
If $v_g\geq1$, the VC covering lemma gives, uniformly over discrete probability measures $Q$ and $0<\varepsilon\leq1$,
\begin{align*}
\cN\rbr{\varepsilon,\cG_\cH,L_2\rbr{Q}}
\leq\rbr{A_0/\varepsilon}^{2v_g}
\end{align*}
for a universal $A_0$. Dudley's entropy integral then yields $\mathfrak R_n\rbr{\cG_\cH}\leq K_0\sqrt{v_g/n}$. If $v_g=0$, all functions in $\cG_\cH$ coincide. For their common representative $h_0$, conditional Jensen's inequality gives
\begin{align*}
\EE_\sigma\abr{\frac1n\sum_{i=1}^n\sigma_i h_0\rbr{\bU_i}}
\leq\frac1n\sqrt{\sum_{i=1}^nh_0\rbr{\bU_i}^2}
\leq\frac1{\sqrt n}.
\end{align*}
Thus $\mathfrak R_n\rbr{\cG_\cH}\leq K_0\sqrt{\rbr{v_g\vee1}/n}$ in both cases. Absorbing $2K_0$ into $K_{\rm VC}$ proves the claim.
\end{proof}

\begin{corollary}[VC/Rademacher generalization guarantee]
\label{cor: vc rademacher joint guarantee}
Let $\delta_1,\delta_2\in\rbr{0,1}$ satisfy $\delta_1+\delta_2<1$, let
$\zeta_n\geq0$, and let $\widehat\omege$ be a
$\zeta_n$-optimal rule in the sense of \eqref{eq: approximate empirical solution},
with margin $r_n=\phi_{\rm VC}\rbr{n,v_g,\delta_1}$; in particular,
\begin{align*}
R_n\rbr{\widehat\omege}\geq
1-\alpha+\phi_{\rm VC}\rbr{n,v_g,\delta_1}.
\end{align*}
Under the assumptions of Lemmas
\ref{lemma: uniform convergence of cost function: vc class} and
\ref{lemma: uniform convergence of violation probability: vc subgraph}, if
$r_n\leq\alpha$, then
\begin{align*}
\PP_{\cD_n}\rbr{R\rbr{\widehat\omege}\geq1-\alpha}\geq1-\delta_1.
\end{align*}
If, in addition, Assumption \ref{assumption: value stability} holds and
$2r_n\leq\bar t_V$, then
\begin{align*}
\PP_{\cD_n}\rbr{C\rbr{\widehat\omege}-V\rbr{\alpha}
\leq2K_Vr_n+2\psi_{\rm Rad}\rbr{n,\cC_\cH,\delta_2}+\zeta_n}
\geq1-\delta_1-\delta_2.
\end{align*}
\end{corollary}
\begin{proof}
If $r_n\leq\alpha$, the safety-probability deviation event gives
$R\rbr{\widehat\omege}\geq R_n\rbr{\widehat\omege}-r_n\geq1-\alpha$.
For $2r_n\leq\bar t_V\leq\alpha$, apply Lemma \ref{thm: joint generic deviations}
with $s_n=\psi_{\rm Rad}\rbr{n,\cC_\cH,\delta_2}$. The lemma gives
$C\rbr{\widehat\omege}\leq V\rbr{\alpha-2r_n}+2s_n+\zeta_n$ on the joint
deviation event. Assumption~\ref{assumption: value stability} at $t=2r_n$
gives the stated bound.
\end{proof}

\subsubsection{Composition through bounded partition complexity}\label{appendix:partition-composition}
We verify the VC premise for piecewise-constant rules by separating the
constraint geometry from how the rules partition contexts. Define the
action-indexed satisfaction class
\begin{align*}
\cG_0:=\cbr{\bz\mapsto\one\cbr{g\rbr{\omege,\bz}\leq0}:
\omege\in\Omega}.
\end{align*}
For any binary class $\cA$, let $\Pi_\cA\rbr{m}$ denote its shatter
coefficient, the largest number of label vectors induced on $m$ points.
For contexts $\bx_1,\ldots,\bx_m$, each $\omege\in\cH$ induces a partition
of $\sbr{m}$ according to equality of the action values
$\omege\rbr{\bx_i}$. Let $N_\cH\rbr{m}$ be the maximum number of such
partitions over all context samples.

\begin{theorem}[Composition with bounded partition complexity]\label{thm: composition bounded partition}
Suppose $v:=\operatorname{VCdim}\rbr{\cG_0}<\infty$, $L\in\mathbb N$,
$A\geq1$, and $\nu\geq0$. Assume every $\omege\in\cH$ takes at most $L$
distinct action values on every finite context sample and
$N_\cH\rbr{m}\leq A m^\nu$. If $v\geq1$, then, for every $m\geq1$,
\begin{align*}
\Pi_{\cG_\cH}\rbr{m}
\leq N_\cH\rbr{m}\sbr{e\rbr{1+m/v}}^{Lv}
\leq A m^\nu\sbr{e\rbr{1+m/v}}^{Lv}.
\end{align*}
Consequently,
\begin{align*}
\operatorname{VCdim}\rbr{\cG_\cH}
=O\rbr{\rbr{\nu+Lv}\log\rbr{2+\nu+Lv}+\log\rbr{2A}}.
\end{align*}
If $v=0$, all members of $\cG_0$ coincide and
$\Pi_{\cG_\cH}\rbr{m}=1$.
\end{theorem}
\begin{proof}
For $v\geq1$, fix $S=\cbr{\rbr{\bx_i,\bz_i}}_{i=1}^m$ and condition on one induced
partition $I_1,\ldots,I_k$, where $k\leq L$. On block $I_\ell$,
$\omege\rbr{\bx_i}$ is constant, so the labels are generated by $\cG_0$ on
$|I_\ell|$ outcome points. Dropping the restriction that the block actions
arise from a common rule, the number of labels for this partition is at most
\begin{align*}
\prod_{\ell=1}^k\Pi_{\cG_0}\rbr{|I_\ell|}
&\leq\prod_{\ell=1}^k\sbr{e\rbr{1+|I_\ell|/v}}^v
\leq\sbr{e\rbr{1+m/v}}^{Lv},
\end{align*}
where the first inequality is Sauer--Shelah. Multiplying by the number of
induced partitions proves the growth bound. For $m\geq v$, set
$q=\nu+Lv$ and bound the right-hand side by $A\rbr{2e}^q m^q$. If $m$ is
shattered, $2^m\leq A\rbr{2e}^q m^q$; standard inversion gives
$m\leq K_{\rm poly}\cbr{q\log\rbr{2q}+\log\rbr{2A}}$ for a universal
$K_{\rm poly}$. Values $m<v$ have the same order. The case $v=0$ is immediate.
\end{proof}

\begin{corollary}[Axis-aligned regression trees]\label{cor: axis aligned tree partition}
Consider vector-valued axis-aligned regression trees on $\RR^{d_x}$ with a shared partition and at most $L$ leaves. Then
\begin{align*}
N_\cH\rbr{m}\leq \operatorname{Bell}\rbr{L}\rbr{8d_x}^{L-1}m^{L-1},
\end{align*}
where $\operatorname{Bell}\rbr{L}$ counts the partitions of $L$ leaves
\citep{rota1964partitions}.
Thus Theorem \ref{thm: composition bounded partition} applies with
$\nu=L-1$. Bounded leaf count alone is not sufficient for an arbitrary split
family; the conclusion uses controlled axis-aligned splits in fixed context
dimension.
\end{corollary}
\begin{proof}
A binary tree with $L$ leaves has at most $L-1$ internal nodes and at most $4^{L-1}$ rooted binary shapes. On a sample of size $m$, an axis-aligned node has at most $d_x\rbr{m+1}\leq2d_xm$ distinct splits. Finally, equality among the values assigned to different leaves can coarsen the leaf partition in at most $\operatorname{Bell}\rbr{L}$ ways. 
Multiplying these bounds proves the display. Separate coordinate-specific trees can be handled by multiplying their partition bounds, with the corresponding larger exponent.
\end{proof}

\subsubsection{Action-indexed satisfaction classes}\label{appendix:base-satisfaction-classes}
The universal VC premise is simply
$\operatorname{VCdim}\rbr{\cG_\cH}<\infty$. For the bounded-partition
reduction above, it remains to control
$v=\operatorname{VCdim}\rbr{\cG_0}$. The following examples cover the affine
constraints used in our newsvendor and portfolio formulations, as well as a
finite maximum used to encode a joint constraint.

\begin{example}[Affine constraint]
If $\Omega\subseteq\RR^\dw$ and
$g\rbr{\omege,\bz}=a\rbr{\bz}^\top\omege-b\rbr{\bz}$,
then $\cG_0$ is a subclass of the pullback of homogeneous halfspaces in
$\RR^{\dw+1}$ under the context map
$\bz\mapsto\rbr{a\rbr{\bz},-b\rbr{\bz}}$. Hence $v\leq\dw+1$.
\end{example}

\begin{example}[Maximum of affine constraints]
If $g\rbr{\omege,\bz}=\max_{j\in\sbr{M}}
\cbr{a_j\rbr{\bz}^\top\omege-b_j\rbr{\bz}}$,
then satisfaction is an intersection of $M$ affine satisfaction events. Allowing a separate parameter for each event only enlarges the class, so the product of the $M$ halfspace growth functions gives $v=O\rbr{\rbr{\dw+1}M\log\rbr{2M}}$.
\end{example}
Each conclusion follows because pullbacks cannot increase the shatter
coefficient. In the max-affine case, put $d=\dw+1$; Sauer--Shelah gives
$\Pi_{\cG_0}\rbr{m}\leq\sbr{e\rbr{1+m/d}}^{Md}$, and inversion yields the
displayed order.


\section{Proofs and Discussions in \Cref{sec:main-results}}\label{appendix:scalar-calibration-proofs}
Before proving Theorems~\ref{thm: conformal tuning expected risk} and~\ref{thm: validation feasibility optimality}, we provide the proof of Lemma \ref{lemma:safety-path-nesting}.

\begin{proof}[Proof of \Cref{lemma:safety-path-nesting}]
For $j<k$, set
$\theta_{jk}:=\rbr{\lambda_k-\lambda_j}/\rbr{1-\lambda_j}\in\sbr{0,1}$.
Then
$\omege_k=\rbr{1-\theta_{jk}}\omege_j+\theta_{jk}\omege_0$.
Whenever $g\rbr{\omege_j\rbr{\bx},\bz}\leq0$, convexity and the safety of
$\omege_0$ imply
\begin{align*}
g\rbr{\omege_k\rbr{\bx},\bz}
\leq\rbr{1-\theta_{jk}}g\rbr{\omege_j\rbr{\bx},\bz}
+\theta_{jk}g\rbr{\omege_0\rbr{\bx},\bz}\leq0.
\end{align*}
Taking probabilities yields the ordering, and $R_p=1$ because
$\lambda_p=1$.
\end{proof}

\begin{proof}[Proof of Theorem~\ref{thm: conformal tuning expected risk}]
Condition on $\mathscr T$, by Lemma \ref{lemma:safety-path-nesting}, the satisfaction indicators are nested along the interpolation path, with \(Y_{i1}\leq\cdots\leq Y_{ip}=1\). For the $n_\val$ validation pairs and one fresh
pair, let $T_i\in\sbr{p}$ be the first-satisfaction index. These $n_\val+1$ indices are
i.i.d., and $1-Y_{ij}=\one\cbr{T_i>j}$. If
$\alpha\geq1/(n_\val+1)$, set
$k:=\lceil(n_\val+1)(1-\alpha)\rceil\leq n_\val$. The conformal acceptance
criterion is equivalent to requiring at least $k$ of
the validation indices to be no larger than $j$, so $j_{\methodC}^*$ is their $k$th
order statistic. Exchangeability of the $n_\val+1$ indices gives
\begin{align*}
\PP\rbr{T_{n_\val+1}>j_{\methodC}^*\mid\mathscr T}
\leq\frac{n_\val+1-k}{n_\val+1}\leq\alpha.
\end{align*}
The left-hand side equals
$\EE_{\cD_\val}\sbr{1-R_{j_{\methodC}^*}\mid\mathscr T}$. If
$\alpha<1/(n_\val+1)$, the rule returns the reference rule and the
same conclusion is immediate.
\end{proof}

\begin{lemma}[First-satisfaction-index DKW bound]\label{lemma: nested path dkw}
Suppose, conditional on $\mathscr T$, that
$Y_{i1}\leq\cdots\leq Y_{ip}=1$ almost surely. Then, conditional on
$\mathscr T$ almost surely,
\begin{align*}
\PP_{\cD_\val}\rbr{
R_j\geq\widehat R_j-M_j^{\methodD}
\text{ for every }j\in\sbr{p}
\,\middle|\,\mathscr T}\geq1-\beta.
\end{align*}
\end{lemma}
\begin{proof}[Proof of Lemma~\ref{lemma: nested path dkw}]
Define $T_i:=\min\cbr{j\in\sbr{p}:Y_{ij}=1}$. The nesting assumption makes
these first-satisfaction indices well defined almost surely. Conditional on
$\mathscr T$, they are i.i.d., $\widehat R_j$ is
their empirical distribution function evaluated at $j$, and
$R_j=\PP\rbr{T_i\leq j\mid\mathscr T}$. Because $\beta<1/2$, the sharp
one-sided DKW inequality of \citet{massart1990tight} applies with the common
margin $M_j^{\methodD}$ and gives
\begin{align*}
\PP\rbr{\widehat R_j-R_j>M_j^{\methodD}
\text{ for some }j\in\sbr{p}\,\middle|\,\mathscr T}\leq\beta.
\end{align*}
On the complementary event, acceptance implies
$R_j\geq\widehat R_j-M_j^{\methodD}\geq1-\alpha$.
\end{proof}

\begin{lemma}[Empirical-Gaussian maximum bound for bounded coordinates]
\label{lemma: empirical gaussian external input}
Let $X_1,\ldots,X_n\in\sbr{0,1}^p$ be i.i.d. with $pn\geq2$, let
$\mu_j=\EE X_{1j}$, $\sigma_j^2=\var\rbr{X_{1j}}$, and
$\bar X_j:=n^{-1}\sum_{i=1}^nX_{ij}$, and form $\widehat\Sigma$,
$\widehat\sigma_j$, $q^{\methodU}_{1-\beta}$, and $q^{\methodN}_{1-\beta}$ as in
\Cref{sec:four-scalar-calibrators}. Fix a coordinate set $J$ such that
$\sigma_j^2\geq b$ for every $j\in J$, where $b\in\rbr{0,1/4}$. Suppose
there is an envelope constant $B_{\rm G}\geq1$ such that, for every $j\in J$ and
$k\in\cbr{1,2}$,
\begin{align*}
\EE\exp\cbr{\frac{|X_{1j}-\mu_j|^2}{B_{\rm G}^2\sigma_j^2}}&\leq2,
&\EE\cbr{\frac{|X_{1j}-\mu_j|}{\sigma_j}}^{2+k}&\leq B_{\rm G}^k.
\end{align*}
There are universal constants $K_{\rm G},k_{\rm G}>0$ such that
\begin{align*}
\PP\rbr{\mu_j\geq\bar X_j-\frac{q^{\methodU}_{1-\beta}}{\sqrt n}
\text{ for all }j\in J}
&\geq1-\beta-K_{\rm G}\rbr{\frac{B_{\rm G}^2\log^7\rbr{pn}}{n}}^{1/6},\\
\PP\rbr{\mu_j\geq\bar X_j-
\frac{q^{\methodN}_{1-\beta}\widehat\sigma_j}{\sqrt n}
\text{ for all }j\in J}
&\quad\geq1-\beta-K_{\rm G}\left\{
\begin{aligned}
&\rbr{\frac{B_{\rm G}^2\log^7\rbr{pn}}{n}}^{1/6}
+\frac{\log^2\rbr{pn}}{\sqrt{nb}}\\[-1mm]
&\quad+p\exp\rbr{-k_{\rm G} bB_{\rm G}^{2/3}n^{2/3}}
\end{aligned}
\right\}.
\end{align*}
\end{lemma}
\begin{proof}[Proof of Lemma~\ref{lemma: empirical gaussian external input}]
The first display follows from Theorem EC.9 of \citet{lam2019combating}, applied to the subvector indexed by $J$. The second is the bounded-coordinate conclusion of their Theorem EC.10, with the variance lower bound $b$. Those results are derived from the high-dimensional Gaussian and empirical-bootstrap approximations of \citet{chernozhukov2017central}.

The cited theorems use conditional critical values for the maximum over $J$. The critical values $q^{\methodU}_{1-\beta}$ and $q^{\methodN}_{1-\beta}$ used here maximize over $[p]$ and $\{j\in[p]: \hat{\sigma}_j>0\}$ respectively, so they are no smaller than their restrictions to $J$. Replacing $|J|$ by $p$ in the error bounds and using these conservative critical values gives the two displays.
\end{proof}

\begin{lemma}[Simultaneous Gaussian lower bounds]
\label{lemma: gaussian calibration lower bounds}
Let $\widetilde\alpha:=\min\cbr{\alpha,1-\alpha}$, suppose
$p n_\val\geq2$, and define
\begin{align*}
\cJ_0:=\cbr{j:\widetilde\alpha/2<R_j<1-\alpha}.
\end{align*}
There are universal constants $K_{\rm G},k_{\rm G}>0$ such that, conditional on $\mathscr T$
almost surely,
\begin{align*}
\PP_{\cD_\val}\rbr{R_j\geq\widehat R_j-M_j^{\methodU}
\text{ for all }j\in\cJ_0\mid\mathscr T}
&\geq1-\beta-\Delta_{\methodU},\\
\PP_{\cD_\val}\rbr{R_j\geq\widehat R_j-M_j^{\methodN}
\text{ for all }j\in\cJ_0\mid\mathscr T}
&\geq1-\beta-\Delta_{\methodN},
\end{align*}
where
\begin{align*}
\Delta_{\methodU}&:=K_{\rm G}\rbr{\frac{\log^7\rbr{p n_\val}}
{n_\val\widetilde\alpha}}^{1/6},\\
\Delta_{\methodN}&:=K_{\rm G}\cbr{
\rbr{\frac{\log^7\rbr{p n_\val}}{n_\val\widetilde\alpha}}^{1/6}
+\frac{\log^2\rbr{p n_\val}}{\sqrt{n_\val\widetilde\alpha}}
+p\exp\rbr{-k_{\rm G}\rbr{n_\val\widetilde\alpha}^{2/3}}}.
\end{align*}
\end{lemma}
\begin{proof}[Proof of Lemma~\ref{lemma: gaussian calibration lower bounds}]
Conditional on $\mathscr T$, the vectors $\rbr{Y_{i1},\ldots,Y_{ip}}$ are i.i.d. in $\sbr{0,1}^p$. The concavity of $r\mapsto r\rbr{1-r}$ and the endpoints of $\rbr{\widetilde\alpha/2,1-\alpha}$ give, for $j\in\cJ_0$,
\begin{align*}
\sigma_j^2=R_j\rbr{1-R_j}\geq\widetilde\alpha/4.
\end{align*}
Moreover, $|Y_{ij}-R_j|\leq1$. With $b=\widetilde\alpha/4$ and
$B_{\rm G}=K_0\widetilde\alpha^{-1/2}$ for a sufficiently large universal constant $K_0$,
\begin{align*}
\EE\exp\cbr{\frac{|Y_{ij}-R_j|^2}{B_{\rm G}^2\sigma_j^2}}\leq2,\qquad
\EE\cbr{\frac{|Y_{ij}-R_j|}{\sigma_j}}^{2+k}
\leq\sigma_j^{-k}\leq B_{\rm G}^k,
\qquad k=1,2.
\end{align*}
Thus all assumptions of Lemma~\ref{lemma: empirical gaussian external input} are
verified. Substitution of $b$ and $B_{\rm G}$, and enlargement of universal
constants, gives the two stated bounds. This argument also covers coordinates
whose empirical variance happens to be zero through the explicit
studentization-error terms.
\end{proof}

\begin{proof}[Proof of Theorem~\ref{thm: validation feasibility optimality}]
\emph{(i) Feasibility.} By Lemma \ref{lemma:safety-path-nesting}, the nesting condition required by Lemma \ref{lemma: nested path dkw} holds for our interpolation path.
For $\methodidx=\methodD$, let $\cE_{\methodD}$ be the simultaneous DKW
event in Lemma~\ref{lemma: nested path dkw}. On $\cE_{\methodD}$, every
accepted candidate has safety probability at least $1-\alpha$. If no candidate is
accepted, Algorithm~\ref{alg: scalar decision rule calibration} returns the
reference rule. Therefore the selected rule is population feasible on
$\cE_{\methodD}$, which has conditional probability at least
$1-\beta=1-\beta-\mathfrak E_{\methodD}$.

Now fix $\methodidx\in\cbr{\methodN,\methodU}$ and let
$\cE_{\methodidx}$ be the simultaneous event in
Lemma~\ref{lemma: gaussian calibration lower bounds}. Define
\begin{align*}
\cE_{\rm low}:=\cbr{\widehat R_j<\widetilde\alpha+M_j^{\methodidx}
\text{ for every }j\text{ with }R_j\leq\widetilde\alpha/2}.
\end{align*}
Since $M_j^{\methodidx}\geq0$, Bernstein's inequality for a Bernoulli mean
gives, for every such $j$,
\begin{align*}
\PP\rbr{\widehat R_j\geq\widetilde\alpha+M_j^{\methodidx}\mid\mathscr T}
\leq\PP\rbr{\widehat R_j\geq\widetilde\alpha\mid\mathscr T}
\leq\exp\rbr{-k_{\rm G} n_\val\widetilde\alpha}.
\end{align*}
The union bound therefore gives $\PP\rbr{\cE_{\rm low}^c\mid\mathscr T}\leq
p\exp\rbr{-k_{\rm G} n_\val\widetilde\alpha}$.

Consider any population-infeasible candidate, so $R_j<1-\alpha$. If
$R_j>\widetilde\alpha/2$, then $j\in\cJ_0$ and, on
$\cE_{\methodidx}$,
\begin{align*}
\widehat R_j-M_j^{\methodidx}\leq R_j<1-\alpha,
\end{align*}
so candidate $j$ fails the acceptance test. If $R_j\leq\widetilde\alpha/2$, then, on $\cE_{\rm low}$,
\begin{align*}
\widehat R_j-M_j^{\methodidx}<\widetilde\alpha\leq1-\alpha,
\end{align*}
so this candidate also fails. Thus no population-infeasible candidate is accepted on
$\cE_{\methodidx}\cap\cE_{\rm low}$.

If any candidates are accepted, the algorithm minimizes cost over population-feasible
candidates only; otherwise it returns the reference rule. Hence the
selected rule is population feasible on $\cE_{\methodidx}\cap\cE_{\rm low}$. The two failure
bounds and a union bound give
\begin{align*}
\PP_{\cD_\val}\rbr{R_{j_{\methodidx}^*}\geq1-\alpha\mid\mathscr T}
\geq1-\beta-\mathfrak E_{\methodidx}.
\end{align*}

\emph{(ii) Pathwise optimality.} Allocate failure probability $\delta/2$
to each of the safety-probability and cost deviations. For the method
$\methodidx$, define $\bar m_{\methodidx}:=\sqrt{\frac{\log\rbr{\kappa_{\methodidx}/\beta}}{2n_\val}}$ and $\eta_{R,\methodidx}:=\sqrt{\frac{\log\rbr{2\kappa_{\methodidx}/\delta}}{2n_\val}}$. For method $\methodD$, $M_j^{\methodD}=\bar m_{\methodD}$. For method $\methodN$, a Gaussian union bound gives $q^{\methodN}_{1-\beta}\leq\sqrt{2\log\rbr{p/\beta}}$, and $\widehat\sigma_j\leq1/2$ gives $M_j^{\methodN}\leq\bar m_{\methodN}$. For method $\methodU$, each $Z_j$ has conditional variance at most $1/4$, so the same union bound gives $q^{\methodU}_{1-\beta}\leq\sqrt{\log\rbr{p/\beta}/2}$ and $M_j^{\methodU}\leq\bar m_{\methodU}$. These statements include $p=1$ and degenerate Gaussian coordinates.

On any nested path, the first-satisfaction indices from
Lemma~\ref{lemma: nested path dkw} make $\widehat R_j$ and $R_j$ an empirical
and a population distribution function. The lower-tail one-sided DKW inequality
\citep{reeve2024short}, applied to the reflected first-satisfaction indices,
therefore gives the following event with conditional
probability at least $1-\delta/2$, simultaneously over all $j$ and without a
union bound, yielding $\eta_{R,\methodD}$. For the Gaussian calibrators on a
finite candidate set, Hoeffding's inequality and a union bound give the
same event with their respective $\eta_{R,\methodidx}$:
\begin{align*}
\widehat R_j\geq R_j-\eta_{R,\methodidx}
\qquad\text{for all }j\in\sbr{p}.
\end{align*}
On this event, every $j$ with
$R_j\geq1-\alpha+\eta_{\methodidx}^{R}$ is accepted because
$\widehat R_j-M_j^{\methodidx}\geq
R_j-\eta_{R,\methodidx}-\bar m_{\methodidx}\geq1-\alpha$. Since costs lie in
$\sbr{-B_c,B_c}$, Hoeffding's inequality and a union bound give
\begin{align*}
\max_{j\in\sbr{p}}\abr{\widehat C_j-C_j}\leq\varepsilon_{\rm cost}/2.
\end{align*}
The complementary event has conditional probability at most
$2p\exp\rbr{-n_\val\varepsilon_{\rm cost}^2/(8B_c^2)}=\delta/2$.
Since $R_p=1$ and $\eta_{\methodidx}^R\leq\alpha$, there exists
at least one candidate satisfying
$R_j\geq 1-\alpha+\eta_{\methodidx}^R$.
On the intersection of the two concentration events,
every such candidate belongs to
$\widehat\cJ_{\methodidx}$.
Thus, by empirical optimality, for every $j$ satisfying
$R_j\geq 1-\alpha+\eta_{\methodidx}^{R}$, we have
\begin{align*}
C_{j_{\methodidx}^*}\leq\widehat C_{j_{\methodidx}^*}+\varepsilon_{\rm cost}/2
\leq\widehat C_j+\varepsilon_{\rm cost}/2\leq C_j+\varepsilon_{\rm cost}.
\end{align*}
Taking the minimum and applying the union bound gives probability
at least $1-\delta$ in part (ii).
For either Gaussian calibrator on a nested path, the same DKW step replaces
$\eta_{R,\methodidx}$ by
$\sqrt{\log\rbr{2/\delta}/\rbr{2n_\val}}$ in the pathwise bound and its
condition $\eta_{\methodidx}^{R}\leq\alpha$, while leaving
$\bar m_{\methodidx}$ unchanged.
\end{proof}

\begingroup
\subsection{Extension to Approximately Safe Reference Rules}
\label{appendix:approx-safe-reference}

In this subsection, we relax the technical restrictions on the safe reference rule and provide corresponding theoretical guarantees. More specifically, we replace the reference condition in Assumption~\ref{assumption: convexity g} in \Cref{sec:scalar-path-setup} by:
\begin{assumption}[Convexity and existence of a high-probability safe reference decision]\label{assumption: convexity g whp}
The decision space $\Omega$ is convex. For every $\bz\in\cZ$,
$g\rbr{\cdot,\bz}$ is convex on $\Omega$. Moreover, there exists a function $\omege_0:\cX\to\Omega$ such that  $\PP\rbr{g(\omege_0(\bx),\bz)\leq0\mid\mathscr T}
\geq1-\varepsilon$, where $0\leq\varepsilon<\alpha$.
\end{assumption}
That is, for the safe reference rule, we replace the almost-sure feasibility certificate with a low-probability violation certificate.  The violation size $\varepsilon$ is fixed conditional on $\mathscr T$. All statements below are conditional on $\mathscr T$ almost surely, with $\beta\in(0,1/2)$.

Recall the indicators $Y_{ij} = \one\cbr{g\rbr{\omege_j\rbr{\bx_i^\val},\bz_i^\val}\leq0}$. Define
\[
\widetilde Y_{ij}:=1-(1-Y_{ij})Y_{ip},\qquad
\widehat{\widetilde R}_j:=\frac1{n_\val}\sum_{i=1}^{n_\val}\widetilde Y_{ij},
\]
with population satisfaction probabilities
\[
\widetilde R_j:=1-\PP\rbr{g(\omege_j(\bx),\bz)>0,\,
g(\omege_0(\bx),\bz)\leq0\mid\mathscr T}.
\]

\begin{lemma}[Modified nesting and risk reduction]
\label{lemma:approx-reference-reduction}
Under Assumption~\ref{assumption: convexity g whp}, we have the following:
\[
\widetilde Y_{i1}\leq\cdots\leq\widetilde Y_{ip}=1,
\qquad
R_j\geq\widetilde R_j-\varepsilon\quad\text{for every }j.
\]
\end{lemma}
\begin{proof}
If $Y_{ip}=0$, all modified satisfaction indicators equal one.
If $Y_{ip}=1$ and $Y_{ij}=1$, then for $j<k$,
$\omege_k=(1-\theta)\omege_j+\theta\omege_p$ with
$\theta=(\lambda_k-\lambda_j)/(1-\lambda_j)\in[0,1]$.
Convexity gives
\[
g(\omege_k(\bx_i^\val),\bz_i^\val)
\leq(1-\theta)g(\omege_j(\bx_i^\val),\bz_i^\val)
+\theta g(\omege_p(\bx_i^\val),\bz_i^\val)\leq0.
\]
This proves modified nesting, and $\widetilde Y_{ip}=1$.
Moreover,
$0\leq\widetilde Y_{ij}-Y_{ij}=(1-Y_{ij})(1-Y_{ip})\leq1-Y_{ip}$.
Taking conditional expectations over fresh pairs, we have
$0\leq\widetilde R_j-R_j\leq1-R_p\leq\varepsilon$, with
$R_p\geq1-\varepsilon$ from Assumption~\ref{assumption: convexity g whp}.
\end{proof}

\begin{prop}[Feasibility calibration]
\label{prop:approx-reference-calibration}
Under Assumption~\ref{assumption: convexity g whp}, for each procedure $\methodidx\in\cbr{\methodC,\methodD,\methodN,\methodU}$, let $j_{\methodidx}^*$ denote the index selected below in this subsection.
\begin{enumerate}[label=(\roman*),leftmargin=*]
\item \emph{Conformal calibration ($\methodC$).} Select the smallest $j$ satisfying
\[
\frac{1+\sum_{i=1}^{n_\val}(1-\widetilde Y_{ij})}{n_\val+1}\leq\alpha-\varepsilon,
\]
returning $p$ if none exists, in particular if $\alpha-\varepsilon<1/(n_\val+1)$.
Then
$\EE_{\cD_\val}[1-R_{j_{\methodC}^*}\mid\mathscr T]\leq\alpha$.

\item \emph{DKW calibration ($\methodD$).} Use the margin
$M_j^{\methodD}$ in~\eqref{eq:margin-D}.
Among candidates with
$\widehat{\widetilde R}_j-M_j^{\methodD}\geq1-\alpha+\varepsilon$, minimize the original
validation cost $\widehat C_j$; return $p$ if the set is empty. Then
\[
\PP_{\cD_\val}\rbr{R_{j_{\methodD}^*}\geq1-\alpha
\mid\mathscr T}\geq1-\beta.
\]

\item \emph{Gaussian calibration.} For $\methodidx\in\{\methodN,\methodU\}$,
use Algorithm~\ref{alg: scalar decision rule calibration}, with
the original indicators, target $\alpha$, and Gaussian margins.
If $p n_\val\geq2$, then
\[
\PP_{\cD_\val}\rbr{R_{j_{\methodidx}^*}\geq1-\alpha
\mid\mathscr T}\geq1-\beta-\mathfrak E_{\methodidx}
\]
with the same approximation-error terms as in
Theorem~\ref{thm: validation feasibility optimality}(i), evaluated at $\alpha$.
\end{enumerate}
\end{prop}
\begin{proof}
\emph{Conformal ($\methodC$).} If $\alpha-\varepsilon<1/(n_\val+1)$, the output is $p$ and
$1-R_p\leq\varepsilon<\alpha$. Otherwise, define
$T_i:=\min\{j:\widetilde Y_{ij}=1\}$ for the validation pairs and one
independent fresh pair. These indices are i.i.d., and
$1-\widetilde Y_{ij}=\one\{T_i>j\}$. Since $\widetilde Y_{ip}=1$, the index $p$ satisfies the selection criterion in  part (i). Its smallest index is the $k$th validation
order statistic, where $k=\lceil(n_\val+1)(1-\alpha+\varepsilon)\rceil\leq n_\val$.
Exchangeability, including possible ties, gives
\[
\EE_{\cD_\val}[1-\widetilde R_{j_{\methodC}^*}\mid\mathscr T]
=\PP(T_{n_\val+1}>j_{\methodC}^*\mid\mathscr T)
\leq\frac{n_\val+1-k}{n_\val+1}\leq\alpha-\varepsilon.
\]
Lemma~\ref{lemma:approx-reference-reduction} now gives the claimed bound.

\emph{DKW ($\methodD$).} Apply Lemma~\ref{lemma: nested path dkw} to
$\widetilde Y_{ij}$. With conditional probability at least $1-\beta$,
$\widetilde R_j\geq\widehat{\widetilde R}_j-M_j^{\methodD}$ for every $j$.
Every accepted candidate then satisfies
$R_j\geq\widetilde R_j-\varepsilon\geq1-\alpha$.
The decision rule $\omege_p$ also satisfies $R_p\geq1-\varepsilon>1-\alpha$.

\emph{Gaussian ($\methodU,\methodN$).} The original vectors $(Y_{i1},\ldots,Y_{ip})$ remain
i.i.d. Bernoulli vectors. Recall $\widetilde\alpha=\min\{\alpha,1-\alpha\}$.
Lemma~\ref{lemma: gaussian calibration lower bounds} rejects every
infeasible candidate with $\widetilde\alpha/2<R_j<1-\alpha$ except on an event of
conditional probability at most $\beta+\Delta_{\methodidx}$, with
$\Delta_{\methodidx}$ as defined there. For $R_j\leq\widetilde\alpha/2$, nonnegative
margins imply that acceptance requires $\widehat R_j\geq1-\alpha\geq\widetilde\alpha$.
Bernstein's inequality and a union bound give
\[
\PP\rbr{\exists j:R_j\leq\widetilde\alpha/2,\ \widehat R_j\geq\widetilde\alpha\mid\mathscr T}
\leq p\exp(-k_{\rm G}n_\val\widetilde\alpha).
\]
Thus the probability of accepting any infeasible candidate is at most
$\beta+\mathfrak E_{\methodidx}$. The fallback is population feasible
because $R_p\geq1-\varepsilon>1-\alpha$. 
\end{proof}

\begin{prop}[Pathwise cost comparison]
\label{prop:approx-reference-optimality}
Assume $|c(\omege,\bz)|\leq B_c$ on $\Omega\times\cZ$ for some $B_c>0$, fix $\delta\in(0,1)$, and recall $\eta_{\methodidx}^{R}$ and
$\varepsilon_{\rm cost}$ from Theorem~\ref{thm: validation feasibility optimality}(ii).
For the selectors in Proposition~\ref{prop:approx-reference-calibration}, define
\begin{align*}
\cJ_{\methodD}
&:=\{j:\widetilde R_j\geq1-\alpha+\varepsilon+\eta_{\methodD}^{R}\},\\
\cJ_{\methodidx}
&:=\{j:R_j\geq1-\alpha+\eta_{\methodidx}^{R}\},
\qquad \methodidx\in\{\methodN,\methodU\}.
\end{align*}
If $\cJ_{\methodidx}\ne\varnothing$, then
\[
\PP_{\cD_\val}\rbr{C_{j_{\methodidx}^*}
\leq\min_{j\in\cJ_{\methodidx}}C_j+\varepsilon_{\rm cost}
\,\middle|\,\mathscr T}\geq1-\delta.
\]
The condition $\eta_{\methodidx}^{R}\leq\alpha-\varepsilon$ suffices for nonemptiness.
\end{prop}
\begin{proof}
For a fixed method, lower-tail one-sided DKW on the modified indices
($\methodD$), or Hoeffding's inequality and a union bound on the original
indicators ($\methodN/\methodU$), combined with the margin bounds in the
proof of Theorem~\ref{thm: validation feasibility optimality}(ii), gives,
with conditional probability at least $1-\delta/2$, simultaneously for all $j\in[p]$,
\begin{align*}
\widehat{\widetilde R}_j-M_j^{\methodD}
&\geq\widetilde R_j-\eta_{\methodD}^{R}
&& (\methodD),\\
\widehat R_j-M_j^{\methodidx}
&\geq R_j-\eta_{\methodidx}^{R}
&& (\methodidx\in\{\methodN,\methodU\}).
\end{align*}
Thus, on this event, every candidate
$j\in\cJ_{\methodidx}$ is accepted by method $\methodidx$.
Hoeffding's inequality also gives
$\max_j|\widehat C_j-C_j|\leq\varepsilon_{\rm cost}/2$ with
conditional failure probability at most
$2p\exp\{-n_\val\varepsilon_{\rm cost}^2/(8B_c^2)\}=\delta/2$.
On the intersection of the two events, empirical
cost minimization implies that, for every
$j\in\cJ_{\methodidx}$,
\[
C_{j_{\methodidx}^*}
\leq\widehat C_{j_{\methodidx}^*}+\varepsilon_{\rm cost}/2
\leq\widehat C_j+\varepsilon_{\rm cost}/2
\leq C_j+\varepsilon_{\rm cost}.
\]
Taking the minimum over $j\in\cJ_{\methodidx}$ and a union bound proves the claim. Finally,
$\widetilde R_p=1$ and $R_p\geq1-\varepsilon$ imply
$p\in\cJ_{\methodidx}$ whenever
$\eta_{\methodidx}^{R}\leq\alpha-\varepsilon$.
\end{proof}

When $\varepsilon=0$, $Y_{ip}=1$ almost surely, so
$\widetilde Y_{ij}=Y_{ij}$; the original calibration
constructions and guarantees are recovered.

\subsubsection{Data-Driven Safe Reference Rule Construction}
\label{appendix:data-driven-safe-reference}
\hypersetup{citecolor=blue}
The safe reference rule need not be known analytically or almost surely feasible.
We can instead construct $\widehat{\omege}_0$ from historical data
$\cD_{\rm ref}$, seeking violation at most $\varepsilon<\alpha$ with
high confidence. This task concerns feasibility, instead of the objective: finding a sufficiently safe rule in a simple class can be easier than solving the contextual chance-constrained optimization problem.

\paragraph{Newsvendor.}
For $N$ i.i.d. historical demands, take the constant rule
$\widehat{\omege}_0(\bx)=\max_{i\in[N]}\bz_i^{\rm ref}$.
For an independent fresh demand,
\[
\PP_{\cD_{\rm ref}}\!\left(
\PP\{\bz>\widehat{\omege}_0(\bx)\mid\cD_{\rm ref}\}>\varepsilon
\right)\leq(1-\varepsilon)^N.
\]
Indeed, this event requires all $N$ observations to lie below a
$(1-\varepsilon)$-quantile, which has probability at most
$(1-\varepsilon)^N$, including distributions with atoms. Neither the
demand distribution nor its support must be known.

\paragraph{Alloy allocation.}
Using the notation of Appendix~\ref{appendix:additional-linear-applications},
collect $N\geq4$ i.i.d. content matrices $\bA^{(i)}$, with rows
$(\ba_j^{(i)})^\top$, and obtain a constant reference by solving
\[
\begin{aligned}
\min_{\omege\in\RR^4}\quad &\1^\top\omege\\
\st\quad &(\ba_j^{(i)})^\top\omege\geq1,
\qquad i\in[N],\ j=1,2,\\
&\omege\geq0,\qquad\1^\top\omege\leq3.
\end{aligned}
\]
The objective is an auxiliary selection criterion. Under the standard convex scenario assumptions, the four-variable bound
\citep{campi2008exact} gives
\[
\PP_{\cD_{\rm ref}}\!\left(
\PP\!\left\{\min_{j=1,2}\ba_j^\top\widehat{\omege}_0(\bx)<1
\,\middle|\,\cD_{\rm ref}\right\}>\varepsilon
\right)
\leq\sum_{i=0}^{3}\binom Ni\varepsilon^i(1-\varepsilon)^{N-i}.
\]
Each matrix is one scenario, with both metal requirements enforced jointly.
This construction does not require known content lower bounds.

\paragraph{Combining confidence.}
Enlarge $\mathscr T$ to include all data used for $\omege^\pre$ and
$\widehat{\omege}_0$. Reference construction may reuse pretraining data,
but $\cD_\val$ must be independent of both. Let $\delta_0$ bound the
probability of construction failure or a returned reference having
violation greater than $\varepsilon$. Conditional on successful construction
with violation at most $\varepsilon$, apply
Proposition~\ref{prop:approx-reference-calibration}. The DKW procedure,
using $\widetilde Y_{ij}$ and risk budget $\alpha-\varepsilon$, then has
overall feasibility failure probability at most $\delta_0+\beta$;
for $\methodN/\methodU$, it is at most
$\delta_0+\beta+\mathfrak E_{\methodidx}$, with
$\methodidx\in\{\methodN,\methodU\}$ and the same approximation errors
as above. These bounds follow by conditioning and combining failure events.
\par
\endgroup

\begingroup
\subsection{Extension to Multiple Safe Reference Rules}
\label{appendix:multiple-safe-references}
In this subsection, we retain the original convexity assumptions but assume the existence of multiple almost-surely safe reference rules. Conditional on $\mathscr T$, we assume the availability of $K$ almost-surely safe reference rules $\omege_0^{(k)}:\cX\to\Omega$. 

We discuss the procedures and guarantees of further selecting among multiple safe reference rules using the original grid. Define
\[
\omege_j^{(k)}=(1-\lambda_j)\omege^\pre+\lambda_j\omege_0^{(k)},
\qquad k\in[K],\quad j\in[p],
\]
and index the original population and validation quantities by $(k,j)$.

For DKW, we retain candidates satisfying
\[
\widehat R_j^{(k)}-\sqrt{\frac{\log(K/\beta)}{2n_\val}}\geq1-\alpha,
\]
and select the one with the lowest validation cost. If none passes, return
$\omege_0^{(1)}$. Each path is nested by Lemma~\ref{lemma:safety-path-nesting}.
Applying the one-sided DKW bound at failure probability $\beta/K$ on each
path and taking a union bound gives simultaneous lower bounds with
conditional probability at least $1-\beta$. Every retained candidate is
then population feasible, so validation-based selection preserves the
original high-confidence feasibility guarantee. 

For $\methodN/\methodU$, use the joint empirical covariance of all $Kp$
indicator coordinates and the original Gaussian critical-value and cost
selection procedures. The Gaussian feasibility bounds of
Theorem~\ref{thm: validation feasibility optimality}(i) apply with $p$
replaced by $Kp$, including in $\mathfrak E_{\methodN}$ and
$\mathfrak E_{\methodU}$.
The union contains every individual path, so its best population cost
among feasible candidates is no larger than that of any single path. 

Therefore, our results can be naturally extended to the case of multiple safe reference rules without sacrificing much theoretical guarantees. In Appendix~\ref{appendix:conservatism-sensitivity}, we further provide experimental results in terms of the sensitivity analysis to multiple safe reference rules.
\par
\endgroup

\begingroup
\subsection{Extension to Nonconvex Decision Space and Constraints}\label{appendix:star-shape}
We can relax the convexity requirement regarding the function $g$ and decision space $\Omega$ in Assumption~\ref{assumption: convexity g} to the following star-shape condition: 
\begin{assumption}[Star-shaped decision and safety sets]
\label{assumption: star-shape}
There exists a function
$\omege_0:\cX\to\Omega$ such that $g\rbr{\omege_0(\bx),\bz}\leq 0$ almost surely. Moreover:
\begin{itemize}
    \item For every $(\bx, \omege) \in \Xscr\times\Omega$ and $t \in [0, 1]$, $(1-t) \omege + t \omege_0(\bx) \in \Omega$;
    \item For almost every $(\bx, \bz)$, every $\omege \in \Omega$, and every $t \in [0, 1]$, if $g(\omege, \bz) \leq 0$, then $g((1-t) \omege + t\omege_0(\bx), z) \leq 0$.
\end{itemize} 
\end{assumption}
This implies that $\Omega$ is star-shaped at $\omege_0(\bx)$, and the set $\{\omege \in \Omega: g(\omege, \bz) \leq 0\}$ is star-shaped at $\omege_0(\bx)$ for almost every $(\bx, \bz)$. The star-shaped sets are widely used as building blocks in the statistics and machine learning areas, e.g., ~\citet{bartlett2005local,hansen2020starshaped}.

In our theoretical analyses, the two star-shaped conditions preserve the subsequent calibration procedures. The star-shapedness of the decision class ensures admissibility of the convex combination. The star-shapedness of the set $\{\omege \in \Omega: g(\omege, \bz) \leq 0\}$ ensures nested satisfaction events, which is required in the conformal and DKW procedures.

Compared with the convexity condition, the star-shapedness condition with respect to the safe reference decision covers additional practically relevant applications. For example, consider a portfolio with a cash asset and a cardinality constraint on the number of risky assets held. Although the decision space is nonconvex, it is star-shaped with respect to the all-cash portfolio, since interpolating toward cash cannot increase the number of risky assets held.
\par
\endgroup

\section{Detailed Experimental Setups and Additional Results}\label{appendix:experiment-setup}

\subsection{Synthetic Data-Generating Processes in \Cref{sec:end-to-end-calibration-results}}\label{app:synthetic-dgp}

Let $a:=\sqrt{3}$.  All context coordinates and primitive shocks below are
independent $\operatorname{Unif}[-a,a]$ variables, and hence have mean zero
and variance one.  Both applications use five context coordinates
$\bx=(x_1,\ldots,x_5)$.  Define the common context-dependent dispersion factor
\begin{align*}
s\rbr{\bx}:=\frac12+\frac{1}{1+\exp\{-2x_2x_4\}},
\end{align*}
which lies in $(1/2,3/2)$.  The control DGP uses shock multiplier one, and
the stress DGP uses $s\rbr{\bx}$.  Thus control and stress have the
same signal functions and bounded primitive shocks and differ in
conditional dispersion.

\paragraph{Newsvendor.}
With an independent shock $\epsilon$, define
\begin{align*}
m_{\rm nv}\rbr{\bx}
&:=8+1.5x_1-x_2+1.2x_1x_3+0.8x_4^2+\sin x_5,\\
z&:=\sbr{m_{\rm nv}\rbr{\bx}+\kappa\rbr{\bx}\epsilon}_+,
\end{align*}
where $\kappa\rbr{\bx}=1$ in the control DGP and
$\kappa\rbr{\bx}=s\rbr{\bx}$ in the stress DGP.  The reference rule is
the analytical demand-support cap.  In particular, with
\begin{align*}
M:=8+a\max\{|1.5-1.2a|,|1.5+1.2a|\}+a+0.8a^2+1,
\end{align*}
the constant caps $M+a$ and $M+1.5a$ are valid for the control and stress DGPs,
respectively; the DGP determines both caps.

\paragraph{Portfolio.}
The cash return is $z_0=.002$.  The four risky conditional means are
\begin{align*}
m_1\rbr{\bx}&=.0100+.006\rbr{.9x_1-.3x_2},\\
m_2\rbr{\bx}&=.0105+.006\rbr{-.8x_1+.7x_2},\\
m_3\rbr{\bx}&=.0110+.006\rbr{.7x_1x_3-.25x_4},\\
m_4\rbr{\bx}&=.0100+.006\rbr{.6\rbr{x_4^2-1}+.55\sin x_5}.
\end{align*}
Using one common shock $\epsilon_0$ and four idiosyncratic shocks
$\epsilon_1,\ldots,\epsilon_4$, the risky returns are
\begin{align*}
z_j=m_j\rbr{\bx}+\kappa\rbr{\bx}
\rbr{.010\epsilon_0+.018\epsilon_j},
\qquad j=1,\ldots,4.
\end{align*}
Again $\kappa\rbr{\bx}=1$ in control and $s\rbr{\bx}$ in stress.  The
all-cash rule serves as the reference rule because its return $.002$ always
exceeds the downside floor $-.01$.

\subsection{Reference-Rule Constructions}\label{appendix:reference-rules}
For newsvendor, the demand-support bounds above give the constant rules
$\omege_0(\bx)=M+a$ for the control DGP and
$\omege_0(\bx)=M+1.5a$ for the stress DGP, each meeting every demand realization.
For portfolio, the all-cash rule has return .002 in the synthetic DGP for both the control and stress cases,
and zero return in excess of cash in the real data evaluation, meeting
the downside floor $-.01$.

These reference rules give explicit feasible candidates and allow the
same interpolation and validation procedures to be applied to the four
problems.

\subsection{Algorithmic Implementation}\label{appendix:training-implementation}

\paragraph{Decision-Rule Classes.} The linear class uses an affine score in the context, and the neural class
uses a fully connected ReLU network with two hidden layers of width 64.
In the synthetic newsvendor study, the scalar score is mapped through a
sigmoid and multiplied by the analytical demand cap. For synthetic
portfolio, five scores are mapped through a softmax to enforce nonnegative
weights summing to one.

The nonparametric RF--SAA class fits a 100-tree random forest with minimum
leaf size five, square-root context subsampling, and at most 256 sampled
training observations per tree. Forest co-occurrence weights define a
local empirical distribution at each context. The newsvendor decision is
its weighted 75th percentile; the portfolio decision selects the asset with
the largest weighted conditional mean return. Calibration treats this
pretrained rule as a black box.

\paragraph{Training and Calibration.}
The first stage fits $\omege^\pre\rbr{\cdot}$ directly for the downstream application.
For the linear and neural classes parameterized by $\theta$, we write the decision rule as $\omege_\theta\rbr{\cdot}$ and
approximate the violation indicator $\one\{u>0\}$ by
$S_{h_{\rm sm}}(u):=\Phi(u/h_{\rm sm})$, where $h_{\rm sm}>0$ is the
smoothing bandwidth and $\Phi$ is the standard normal cumulative distribution
function. We solve
the smoothed empirical program
\begin{align*}
\min_\theta\quad &C_n\rbr{\omege_\theta}
 =\frac{1}{n}\sum_{i=1}^{n}
 c\rbr{\omege_\theta\rbr{\bx_i},\bz_i}\\
\st\quad &\widehat h(\theta)
 :=\frac{1}{n}\sum_{i=1}^{n}
 S_{h_{\rm sm}}\rbr{g\rbr{\omege_\theta\rbr{\bx_i},\bz_i}}
 -\alpha\leq0.
\end{align*}
Writing $\widehat L(\theta,\mu):=C_n\rbr{\omege_\theta}
+\mu\widehat h(\theta)$ for multiplier $\mu\geq0$, we use the Adam optimizer on
minibatches to decrease $\widehat L$ in $\theta$ and projected dual ascent
$\mu\leftarrow[\mu+\eta_\mu\widehat h(\theta)]_+$ with step size
$\eta_\mu>0$. The synthetic bandwidths
are $h_{\rm sm}=.1$ for newsvendor and $.005$ for portfolio; the corresponding
real-data values are $.02$ and $.005$. The RF--SAA extension evaluates the
calibration interface with a nonparametric, nondifferentiable pretrained rule.

The second stage fixes the pretrained rule before using validation data. Across the
synthetic study we evaluate conformal risk calibration ($\methodC$), DKW calibration
($\methodD$), and normalized and unnormalized Gaussian calibration
($\methodN/\methodU$). Here method $\methodC$ applies the corrected empirical binary risk
directly to our interpolation path. For comparisons among calibrators, we
use the same $\omege^\pre\rbr{\cdot}$, $\omege_0\rbr{\cdot}$, and interpolation path. Gaussian
critical values use 10,000 draws and a binomial-certified upper order statistic;
their theoretical interpretation retains the approximation errors in
part~(i) of \Cref{thm: validation feasibility optimality}.

\subsection{Running Time Discussion}\label{app:runningtime}
Each synthetic application--class--DGP combination uses 3,600 observations for
pretraining. Calibration evaluates the 101 path candidates on the safety-parameter grid
$\lambda_j\in\{0,.01,\ldots,1\}$ using validation data, and
performance is evaluated on test data with 10,000 independent observations. The
primary validation size is 1,200, with nested samples of sizes 300, 600,
800, and 1,000 used for the sample-size sensitivity. The four calibrators use exactly the same pretrained rule, reference rule,
safety-parameter grid, validation data, and test data.

For each class and DGP, the primary study has 200 repetitions that keep
the pretrained rule fixed and redraw validation and test data. Ten additional
repetitions redraw all three samples and repeat pretraining. Paired random
seeds align comparisons across calibrators and confidence levels. Pooled summaries give
equal weight to the three classes and two DGPs; counts sum over the
corresponding repetitions. Chance-constraint targets are marginal over
$(\bx,\bz)$.

\paragraph{Calibration overhead.}
Table~\ref{tab:synthetic-runtime} reports one measured pretraining time and
the mean complete calibration-stage time. The latter includes validation
prediction, summarizing all 101 path candidates, and applying the
specified calibrator.

\begin{table}[!htbp]
\caption{Runtime (seconds) by application, DGP, and pretrained decision-rule
class. Pretrain reports one fit; calibrator column averages 200 complete
calibration runs. Methods $\methodD/\methodN/\methodU$ use 95\% confidence.}
\centering
\scriptsize
\begin{tabular}{lllccccc}
\toprule
Application & DGP & Rule class & Pretrain & $\methodC$ & $\methodD$ & $\methodN$ & $\methodU$ \\
\midrule
Newsvendor & Control & Linear & 1.722 & .002 & .002 & .009 & .012 \\
 &  & Neural & 2.753 & .003 & .003 & .007 & .012 \\
 &  & RF--SAA & 1.140 & .159 & .159 & .164 & .167 \\
 & Stress & Linear & 1.415 & .003 & .003 & .010 & .014 \\
 &  & Neural & 5.572 & .004 & .004 & .007 & .013 \\
 &  & RF--SAA & 1.167 & .169 & .169 & .174 & .177 \\
\addlinespace
Portfolio & Control & Linear & 4.340 & .004 & .004 & .015 & .019 \\
 &  & Neural & 1.047 & .004 & .005 & .015 & .019 \\
 &  & RF--SAA & 1.751 & .616 & .616 & .631 & .635 \\
 & Stress & Linear & 28.794 & .005 & .005 & .021 & .024 \\
 &  & Neural & 2.650 & .006 & .006 & .024 & .026 \\
 &  & RF--SAA & 1.776 & .838 & .838 & .862 & .865 \\
\bottomrule
\end{tabular}

\label{tab:synthetic-runtime}
\end{table}

\FloatBarrier
\begingroup
\subsection{Effect of Pretraining Pipelines}
\label{appendix:pretraining-pipelines}

We compare the chance-trained NN with a task-only NN and prediction-first
and decision-focused pipelines. For newsvendor, a Gaussian demand model is
trained by negative log likelihood or by task-based learning through the
newsvendor optimizer \citep{donti2017task}. For portfolio, return predictors
are trained by mean squared error or SPO+ \citep{elmachtoub2022smart}.
The additional rules omit the chance constraint during pretraining and
retain the original decision domain. All networks use two hidden layers
of 64 units. Each prediction-first/decision-focused pair shares its
architecture, initialization, and training data.

We retain the DGPs, reference rules, and calibration settings of
Section~\ref{sec:end-to-end-calibration-results}. Each DGP uses 200 paired repetitions with 1,200 validation and
10,000 test observations, plus ten complete retrainings.
Calibrators $\methodD/\methodN/\methodU$ use 95\% nominal confidence,
and $\methodC$ controls expected violation.

\begin{figure}[!htbp]
\centering
\includegraphics[width=\textwidth]{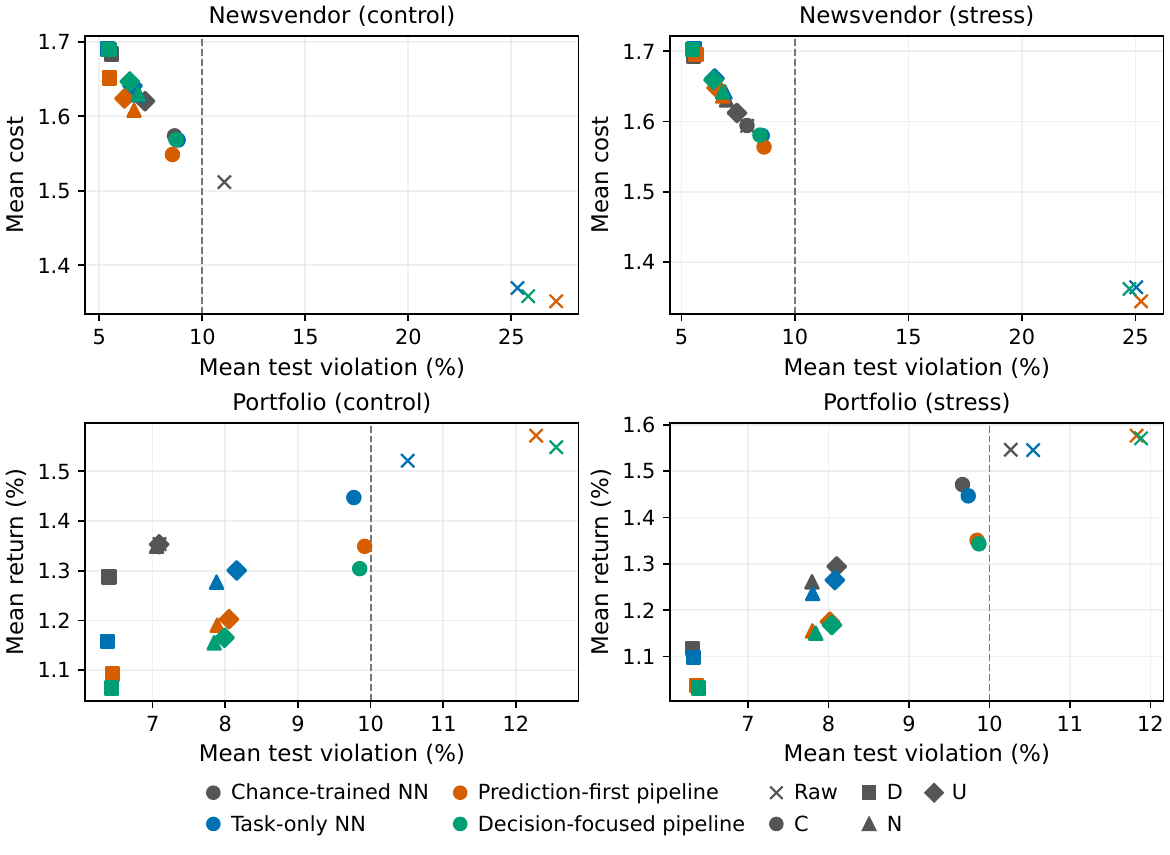}
\caption{Pretraining ablation averaged over 200 repetitions per DGP.
Colors identify pretraining pipelines and markers identify calibrators.
Prediction-first/decision-focused denotes NLL/task-based learning for
newsvendor and MSE/SPO+ for portfolio. The dashed line is the 10\%
violation target.}
\label{fig:pretraining-pipeline-ablation}
\end{figure}

\begin{table}[!htbp]
\centering
\caption{Mean objective / violation (\%) / test-pass rate (\%) over
200 paired repetitions per DGP. Objective is cost for newsvendor and
return (\%) for portfolio. Raw denotes the uncalibrated rule.}
\label{tab:pretraining-pipeline-ablation}
\footnotesize
\setlength{\tabcolsep}{3pt}
\resizebox{\textwidth}{!}{\begin{tabular}{llccccc}
\toprule
DGP & Pretraining & Raw & $\methodC$ & $\methodD$ & $\methodN$ & $\methodU$ \\
\midrule
\multicolumn{7}{c}{\textit{Newsvendor (cost)}} \\
\midrule
Control & Chance-trained NN & 1.512/11.08/0 & 1.574/8.66/90.5 & 1.683/5.61/100 & 1.635/6.80/100 & 1.620/7.22/100 \\
 & Task-only NN & 1.369/25.30/0 & 1.568/8.83/90.5 & 1.691/5.41/100 & 1.629/6.92/100 & 1.641/6.61/100 \\
 & NLL + optimizer & 1.352/27.18/0 & 1.549/8.55/85.5 & 1.652/5.50/100 & 1.608/6.69/100 & 1.624/6.23/100 \\
 & Task-based DFL & 1.359/25.82/0 & 1.569/8.72/71.5 & 1.690/5.46/100 & 1.630/6.89/100 & 1.647/6.48/100 \\
\cmidrule(lr){1-7}
Stress & Chance-trained NN & 1.594/7.90/100 & 1.594/7.89/100 & 1.693/5.54/100 & 1.631/6.98/100 & 1.612/7.45/100 \\
 & Task-only NN & 1.364/25.03/0 & 1.580/8.56/86.5 & 1.703/5.57/100 & 1.642/6.92/100 & 1.661/6.46/100 \\
 & NLL + optimizer & 1.344/25.25/0 & 1.564/8.64/93 & 1.695/5.65/100 & 1.636/6.82/100 & 1.648/6.55/100 \\
 & Task-based DFL & 1.362/24.74/0 & 1.581/8.46/80.5 & 1.703/5.49/100 & 1.642/6.82/100 & 1.659/6.41/100 \\
\midrule
\multicolumn{7}{c}{\textit{Portfolio (return, \%)}} \\
\midrule
Control & Chance-trained NN & 1.354/7.09/100 & 1.354/7.09/100 & 1.287/6.40/100 & 1.350/7.05/100 & 1.353/7.09/100 \\
 & Task-only NN & 1.521/10.51/3 & 1.447/9.77/55 & 1.158/6.38/100 & 1.277/7.88/98.5 & 1.301/8.16/97 \\
 & MSE + optimizer & 1.572/12.28/0 & 1.349/9.92/56.5 & 1.092/6.45/100 & 1.190/7.89/99.5 & 1.202/8.05/99 \\
 & SPO+ & 1.548/12.55/0 & 1.304/9.85/57 & 1.064/6.43/100 & 1.155/7.85/99.5 & 1.165/7.99/99.5 \\
\cmidrule(lr){1-7}
Stress & Chance-trained NN & 1.546/10.26/19 & 1.471/9.66/65.5 & 1.117/6.31/100 & 1.261/7.79/98.5 & 1.294/8.10/96 \\
 & Task-only NN & 1.545/10.54/4.5 & 1.447/9.74/61.5 & 1.098/6.32/100 & 1.236/7.80/98.5 & 1.265/8.08/96.5 \\
 & MSE + optimizer & 1.576/11.83/0 & 1.351/9.85/58.5 & 1.037/6.36/100 & 1.155/7.80/98 & 1.175/8.02/96.5 \\
 & SPO+ & 1.571/11.88/0 & 1.343/9.87/61 & 1.032/6.38/100 & 1.150/7.84/98.5 & 1.168/8.04/96.5 \\
\bottomrule
\end{tabular}
}
\end{table}

Figure~\ref{fig:pretraining-pipeline-ablation} and
Table~\ref{tab:pretraining-pipeline-ablation} show effective calibration
across these pipelines. The chance-trained NN yields higher calibrated
portfolio returns under all four calibrators, whereas the newsvendor
ranking varies. Independent retrainings retain the portfolio ordering.
\FloatBarrier
\par
\endgroup

\subsection{Complete Real Data Results}
\label{appendix:complete-historical-results}
We report the results of all the real datasets in  Table~\ref{tab:historical-applications-full}, including the uncalibrated pretrained rules. Within each dataset and class,
the four calibrators use the same pretrained rule, validation
observations, and 101 path candidates. Newsvendor calibration uses one
binary stockout indicator per SKU--day.

For the newsvendor problem, we set the safe reference decision for each dataset as ordering 1.5 times the greatest observed demand during the training period, with a minimum of one, while ordering 0 quantities under the known Restaurant
closure days. This rule has zero violations on validation
data and on the reported test windows: 0/2,660 for Bakery, 0/196 for Restaurant, and 0/14,000 for SID. For the portfolio problem, the safe reference decision is all cash. This rule has zero excess return and 0/186 violations in each panel.

\begin{table}[!htbp]
\centering
\caption{Complete real data test results. Entries report objective value /
violation rate (\%). Objective value is normalized cost for newsvendor and
annualized excess return (\%) for portfolio. \emph{Raw} is the uncalibrated
pretrained rule. Bold marks best objective among entries with violation at
most 10\%.}
\label{tab:historical-applications-full}
\scriptsize
\setlength{\tabcolsep}{2.5pt}
\resizebox{\textwidth}{!}{%
\begin{tabular}{@{}llccccc@{}}
\toprule
Dataset / panel & Pretrained rule class & Raw & $\methodC$ & $\methodD$ & $\methodN$ & $\methodU$ \\
\midrule
\multicolumn{7}{@{}l}{\textit{Newsvendor}} \\
Bakery & Linear
  & \textbf{.974} / 4.21 & \textbf{.974} / 4.21 & \textbf{.974} / 4.21 & \textbf{.974} / 4.21 & \textbf{.974} / 4.21 \\
& Neural
  & .386 / 17.14 & .411 / 12.41 & .429 / 10.26 & .411 / 12.41 & .411 / 12.41 \\
& RF--SAA
  & \textbf{.495} / 7.22 & .519 / 6.24 & .543 / 5.64 & .519 / 6.24 & .519 / 6.24 \\
\addlinespace
Restaurant & Linear
  & \textbf{1.101} / 6.63 & \textbf{1.101} / 6.63 & 1.310 / 2.04 & 1.186 / 4.59 & 1.164 / 5.10 \\
& Neural
  & .975 / 10.71 & \textbf{1.126} / 6.12 & 1.334 / 3.57 & 1.227 / 4.08 & 1.227 / 4.08 \\
& RF--SAA
  & .570 / 23.47 & \textbf{.785} / 5.10 & .945 / 2.55 & .847 / 4.08 & .879 / 3.06 \\
\addlinespace
SID & Linear
  & \textbf{.360} / 1.56 & \textbf{.360} / 1.56 & \textbf{.360} / 1.56 & \textbf{.360} / 1.56 & \textbf{.360} / 1.56 \\
& Neural
  & .193 / 27.51 & \textbf{.246} / 6.75 & \textbf{.246} / 6.75 & \textbf{.246} / 6.75 & \textbf{.246} / 6.75 \\
& RF--SAA
  & .229 / 38.16 & \textbf{.375} / 1.97 & .393 / 1.58 & .393 / 1.58 & .393 / 1.58 \\
\midrule
\multicolumn{7}{@{}l}{\textit{Portfolio}} \\
Size--BM 6 & Linear
  & 6.96 / 24.73 & 2.20 / 11.29 & .99 / 3.23 & \textbf{1.58} / 7.53 & 1.27 / 4.84 \\
& Neural
  & 4.83 / 13.98 & \textbf{1.97} / 9.14 & 1.05 / 3.76 & 1.62 / 6.45 & 1.52 / 5.91 \\
& RF--SAA
  & 7.30 / 19.89 & 1.43 / 10.22 & .69 / 3.76 & \textbf{1.10} / 8.06 & .92 / 6.45 \\
\addlinespace
Industry 10 & Linear
  & 7.54 / 25.27 & \textbf{1.87} / 9.14 & .93 / 2.15 & 1.41 / 6.99 & 1.03 / 3.76 \\
& Neural
  & 6.24 / 18.28 & \textbf{1.74} / 6.99 & 1.08 / .54 & 1.61 / 2.69 & 1.28 / 1.08 \\
& RF--SAA
  & 5.84 / 26.88 & \textbf{1.23} / 7.53 & .76 / .54 & 1.14 / 3.23 & .91 / .54 \\
\addlinespace
Size--Inv. 25 & Linear
  & 8.90 / 28.49 & 1.79 / 11.29 & .93 / 2.15 & \textbf{1.36} / 6.45 & 1.07 / 4.84 \\
& Neural
  & 7.52 / 21.51 & \textbf{1.67} / 8.60 & 1.20 / 2.15 & 1.64 / 4.84 & 1.45 / 3.23 \\
& RF--SAA
  & 6.15 / 25.81 & 1.30 / 11.83 & .60 / 4.30 & \textbf{.88} / 8.60 & .77 / 6.45 \\
\addlinespace
Industry 30 & Linear
  & 9.19 / 26.88 & \textbf{2.15} / 9.68 & 1.08 / .54 & 1.81 / 2.69 & 1.29 / 1.08 \\
& Neural
  & 5.37 / 25.27 & 1.87 / 10.22 & .94 / 2.15 & \textbf{1.35} / 5.38 & 1.17 / 4.84 \\
& RF--SAA
  & 5.10 / 31.18 & .76 / 8.06 & .67 / 1.08 & \textbf{1.02} / 3.23 & .85 / 2.69 \\
\bottomrule
\end{tabular}
}
\end{table}

\FloatBarrier
\subsection{Sensitivity Analysis}
\label{appendix:conservatism-sensitivity}

\begingroup
In this section, we provide sensitivity analyses across different algorithmic components in our pretrain-then-calibrate framework, including the choice of safe reference rule, the validation sample size and retraining procedure, the pretraining objective, calibration confidence and the cost\&test-pass tradeoff.

\paragraph{Safe reference.}
\label{appendix:safe-reference-sensitivity}
We fix the original pretrained NN separately for the control and stress
portfolio DGPs. Alongside all cash, we use cash mixed with each risky
asset and with the equally weighted risky basket. Let $\ell$ contain the
analytical lower bounds on the four risky returns. For each risky direction
$v\in\{e_1,\ldots,e_4,\tfrac14\mathbf1\}$, set
\[
\rho(v)=\frac{.012}{.002-\ell^\top v},\qquad
\omege_0(v)=(1-\rho(v),\rho(v)v).
\]
Since $\ell^\top v<-.01$, these five references lie on the simplex.
Their realized return is at least $(1-\rho(v))\,.002+\rho(v)\ell^\top v=-.01$.
The references are specified from the known support bounds.

We retain $\alpha=.10$, $p=101$, and $\beta=.05$ for
$\methodD/\methodN/\methodU$. Each DGP uses the original 200 paired
validation/test draws, with $n_\val=1{,}200$ and 10,000 test observations.
We calibrate each reference individually and compare with joint selection
over all $K=6$ paths. As in Appendix~\ref{appendix:multiple-safe-references},
$\methodD$ uses the adjusted DKW margin, while $\methodN/\methodU$ use
joint Gaussian calibration over all $Kp$ candidates; different paths may
select different safety parameters.

``Separate, then select'' applies the original calibrator to each path
and chooses the output with the lowest validation cost; these comparisons
are exploratory. For $\methodC$, ``Combined failures'' applies the original
conformal criterion to the indicator that any path violates the constraint
at a given $\lambda_j$, then selects the lowest-validation-cost path at the
first passing $\lambda_j$. This variant targets expected violation at a
shared safety parameter.

\begin{table}[!htbp]
\centering
\caption{Safe reference sensitivity with a fixed pretrained NN.
Entries give mean return (\%) / violation (\%) / test-pass rate (\%) over
200 paired repetitions per DGP. Named references are calibrated
individually; other rows select over all six paths.
$\methodD/\methodN/\methodU$ use 95\% nominal confidence for individual
and joint calibration; $\methodC$ targets expected violation.
Separate-then-select rows are exploratory, and test-pass rates for
$\methodC$ are descriptive.}
\label{tab:safe-reference-sensitivity}
\footnotesize
\begin{tabular}{llcc}
\toprule
Calibrator & Reference / selection & Control & Stress \\
\midrule
$\methodD$ & All cash & 1.287/6.40/100 & 1.117/6.31/100 \\
 & Cash + asset 1 & 1.285/6.42/100 & 1.124/6.33/100 \\
 & Cash + asset 2 & 1.281/6.41/100 & 1.122/6.34/100 \\
 & Cash + asset 3 & 1.292/6.41/100 & 1.137/6.32/100 \\
 & Cash + asset 4 & 1.290/6.40/100 & 1.134/6.33/100 \\
 & Cash + equal risky & 1.288/6.41/100 & 1.129/6.30/100 \\
 & Joint $K=6$ & 1.225/5.68/100 & 1.071/5.62/100 \\
\midrule
$\methodN$ & All cash & 1.350/7.05/100 & 1.261/7.79/98.5 \\
 & Separate, then select & 1.350/7.06/100 & 1.290/7.98/98 \\
 & Joint $K=6$ & 1.346/7.01/100 & 1.264/7.71/98.5 \\
\midrule
$\methodU$ & All cash & 1.353/7.09/100 & 1.294/8.10/96 \\
 & Separate, then select & 1.353/7.09/100 & 1.321/8.27/96 \\
 & Joint $K=6$ & 1.353/7.09/100 & 1.312/8.17/97 \\
\midrule
$\methodC$ & All cash & 1.354/7.09/100 & 1.471/9.66/65.5 \\
 & Separate, then select & 1.354/7.09/100 & 1.481/9.73/63 \\
 & Combined failures & 1.354/7.09/100 & 1.453/9.46/67.5 \\
\bottomrule
\end{tabular}
\end{table}

Across the individually calibrated references, returns vary modestly,
while violation rates and test-pass rates remain similar. The benefit of
multiple paths depends on the calibrator and DGP. Joint $\methodU$
improves return in the stress DGP, whereas joint $\methodN$ shows little
change. Under the union-bound correction used here, joint $\methodD$
is more conservative and yields lower return. For $\methodC$, separate
calibration followed by selection improves return in the stress DGP,
with mean violation below the target empirically; combined-failure
calibration reduces both return and violation. Thus, individual reference
choice has modest effects in these settings, but additional paths do not
ensure finite-sample objective improvement.
\FloatBarrier
\par
\endgroup

\begin{figure}[!htbp]
\centering
\includegraphics[width=\textwidth]{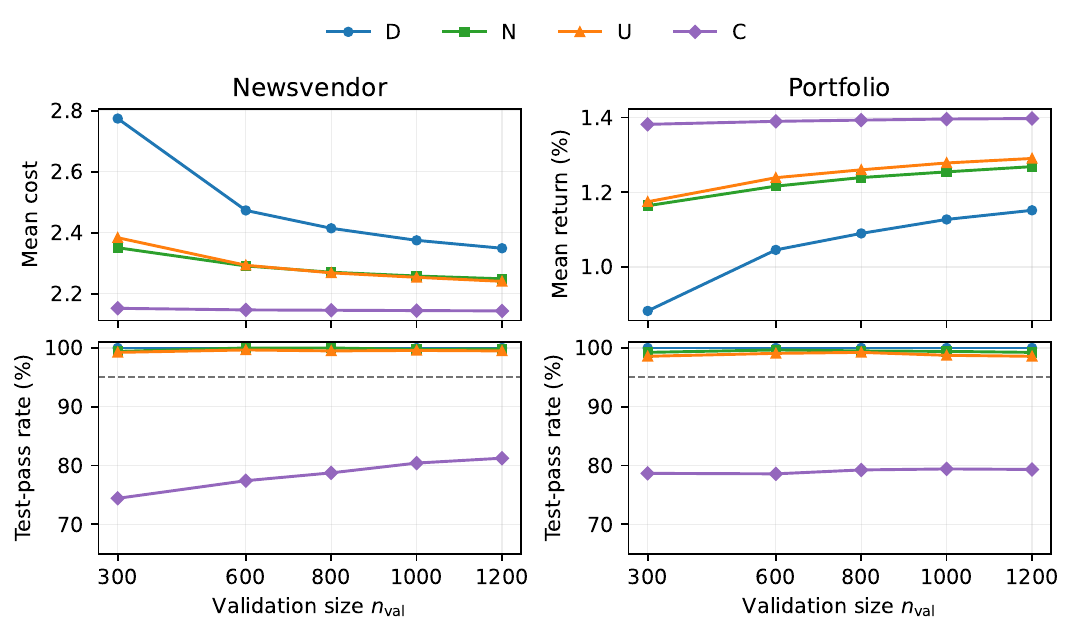}
\caption{Validation-size sensitivity over linear, neural, and RF--SAA
pretrained decision-rule classes and two DGPs. Objective is cost for
newsvendor and return (\%) for portfolio. The dashed line marks a 95\%
test-pass rate; each point pools 1,200 repetitions.}
\label{fig:synthetic-calibration-size}
\end{figure}

\paragraph{Validation sample size and retraining.}
Figure~\ref{fig:synthetic-calibration-size} averages over the three retained
classes and two DGPs, with 1,200 repetitions per application and validation
size. As $n_\val$ increases from 300 to 1,200, the high-confidence
calibrators become less conservative while retaining high test-pass
rates. DKW passes every repetition at all five sizes; $\methodC$ has pass
rates between 74\% and 82\%.

At $n_\val=1{,}200$, the ten complete-retraining repetitions per class and
DGP yield 60 runs per application. DKW passes all 60 in both applications;
each Gaussian procedure passes 60 newsvendor and 59 portfolio runs.
Conformal calibration passes 49 and 47, respectively. The distinction
between the procedures therefore also appears when training variability
is included.

\paragraph{Pretraining objective.}
Table~\ref{tab:historical-base-tuner-ablation} compares chance-constrained
and task-only pretraining for the linear and neural portfolio classes
across four panels, giving eight panel--class combinations. Every
uncalibrated rule violates the 10\% target under both objectives.
With DKW, all eight combinations meet the target, with mean return
1.02\% after chance-constrained pretraining and .93\% after task-only
pretraining. Conformal calibration increases mean return to about 1.91\%
for both objectives and passes five and three combinations,
respectively. In this ablation, the calibration choice accounts for
more of the observed conservatism than the pretraining objective.

\begin{table}[!htbp]
\centering
\caption{Real world portfolio pretraining--calibration ablation at
$\alpha=.10$, averaged over linear and neural rules and four panels. Return
is annualized excess return, downside is the frequency of excess return below
$-1\%$, and cash is mean allocation; all use test data. Bold marks the highest
return among procedures feasible in all eight combinations.}
\label{tab:historical-base-tuner-ablation}
\scriptsize
\begin{tabular*}{\textwidth}{@{\extracolsep{\fill}}llrrrr@{}}
\toprule
Pretraining & Calibration & Return (\%) & Downside (\%) & Cash (\%) & Feasible cells \\
\midrule
Chance-constrained & None & 7.07 & 23.05 & 22.67 & 0/8 \\
Chance-constrained & $\methodD$ & \textbf{1.02} & 2.08 & 89.95 & 8/8 \\
Chance-constrained & $\methodC$ & 1.91 & 9.54 & 79.53 & 5/8 \\
Task-only & None & 9.12 & 27.42 & 4.74 & 0/8 \\
Task-only & $\methodD$ & \textbf{.93} & 2.49 & 89.90 & 8/8 \\
Task-only & $\methodC$ & 1.91 & 10.35 & 79.73 & 3/8 \\
\bottomrule
\end{tabular*}

\end{table}

Changing $\alpha$ changes both pretraining and calibration. For linear
and neural rules with DKW calibration, increasing $\alpha$ from .10 to .30
reduces mean cash from 89.95\% to 59.24\% and increases annualized excess
return from 1.02\% to 4.08\%; downside frequency on test data rises from 2.08\% to
18.21\%. These are averages over the same eight panel--class combinations.

\begin{figure}[!htbp]
\centering
\includegraphics[width=\textwidth]{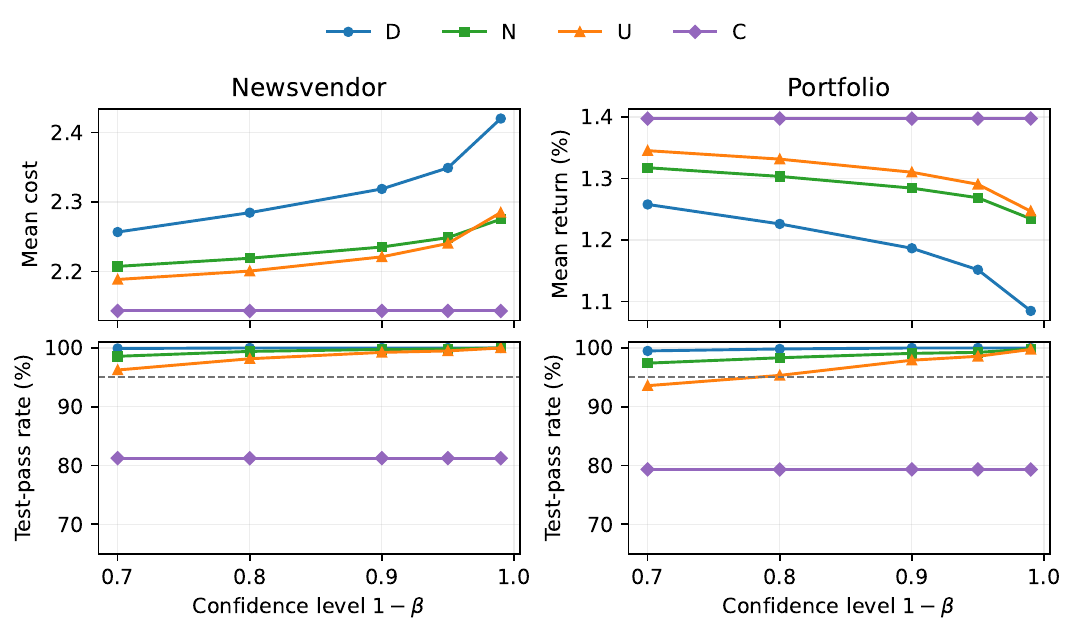}
\caption{Synthetic confidence sensitivity at $n_\val=1{,}200$ and
$n_\te=10{,}000$, pooled over three classes and two DGPs
(1,200 repetitions per application, calibrator, and confidence level).
Objective is cost for newsvendor and return (\%) for portfolio. The dashed
line marks a 95\% test-pass rate.}
\label{fig:synthetic-confidence-sensitivity}
\end{figure}

\paragraph{Calibration confidence.}
Figure~\ref{fig:synthetic-confidence-sensitivity} varies $1-\beta$ while
holding the pretrained rules, interpolation paths, validation size fixed. Across 70\%, 80\%, 90\%, 95\%, and 99\% confidence, higher confidence
makes each high-confidence calibrator more conservative and generally raises
its test-pass rate. The conformal calibrator appears as a horizontal
reference because its criterion is invariant to $\beta$.

\begingroup
\paragraph{Cost \& test-pass tradeoff.}
Figure~\ref{fig:linear-newsvendor-cost-pass} presents the linear-newsvendor
subset of Figure~\ref{fig:synthetic-confidence-sensitivity} as mean test cost
versus observed test-pass rate, using the same pretrained rules,
interpolation paths, and calibration samples. This view compares the costs
of the calibrators at similar observed levels of feasibility. Test-pass
rate is the fraction of repetitions whose test violation rate is at most
$\alpha$ and differs from the nominal confidence $1-\beta$.

\begin{figure}[!htbp]
\centering
\includegraphics[width=\textwidth]{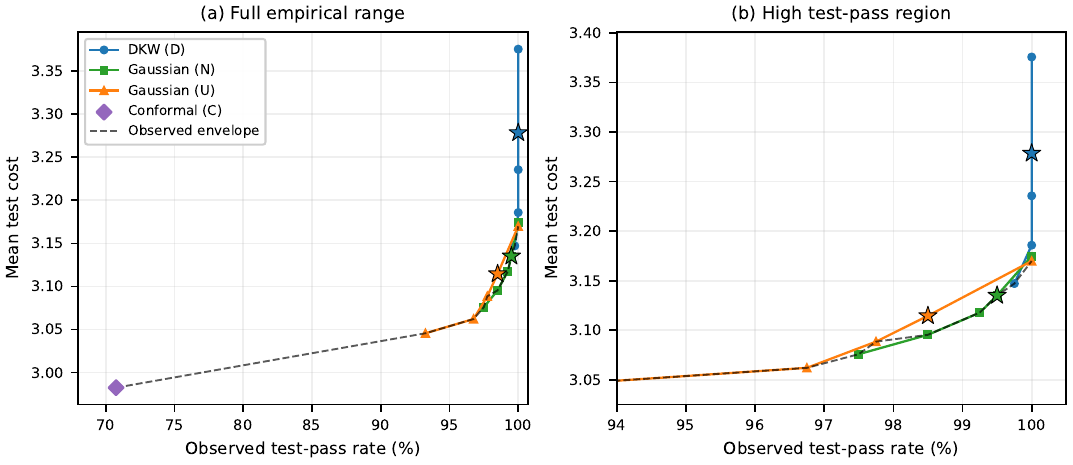}
\caption{Mean test cost versus observed test-pass rate for linear newsvendor
pooled over control and stress DGPs. Curves connect the nominal confidence
levels in Figure~\ref{fig:synthetic-confidence-sensitivity}; stars mark the
default confidence. Conformal calibration ($\methodC$) is a single point
because its criterion does not depend on $\beta$. The dashed line joins
non-dominated tested settings, and the right panel enlarges the high
test-pass region.}
\label{fig:linear-newsvendor-cost-pass}
\end{figure}

\par
\endgroup

The real data portfolio sensitivity shows a similar objective gain
(Table~\ref{tab:confidence70-portfolio}). Linear and neural rules meet the
10\% downside target on test data in all four panels under both confidence
settings.
For RF--SAA, 70\% DKW and unnormalized Gaussian remain feasible in all
panels; normalized Gaussian reaches 10.22\% downside on
Size--Investment~25.

\begin{table}[!htbp]
\caption{Real data portfolio confidence sensitivity, averaged over four
panels. Return is annualized excess return, and downside is the test frequency
of monthly excess return below $-1\%$. Feas.\ counts panels meeting the 10\%
target. Bold marks the highest return among calibrators feasible in all four
panels; both confidence levels are retrospective.}
\centering
\scriptsize
\begin{tabular}{llrrcrrc}
\toprule
& & \multicolumn{3}{c}{95\% confidence} & \multicolumn{3}{c}{70\% confidence} \\
\cmidrule(lr){3-5}\cmidrule(lr){6-8}
Rule class & Selector & Return (\%) & Downside (\%) & Feas. & Return (\%) & Downside (\%) & Feas. \\
\midrule
Linear & $\methodD$ & .98 & 2.02 & 4/4 & 1.33 & 4.57 & 4/4 \\
 & $\methodN$ & \textbf{1.54} & 5.91 & 4/4 & \textbf{1.68} & 7.53 & 4/4 \\
 & $\methodU$ & 1.16 & 3.63 & 4/4 & 1.58 & 6.32 & 4/4 \\
\addlinespace
Neural & $\methodD$ & 1.07 & 2.15 & 4/4 & 1.39 & 3.90 & 4/4 \\
 & $\methodN$ & \textbf{1.55} & 4.84 & 4/4 & \textbf{1.72} & 6.32 & 4/4 \\
 & $\methodU$ & 1.36 & 3.76 & 4/4 & 1.64 & 6.18 & 4/4 \\
\addlinespace
RF--SAA & $\methodD$ & .68 & 2.42 & 4/4 & .92 & 4.57 & 4/4 \\
 & $\methodN$ & \textbf{1.03} & 5.78 & 4/4 & 1.17 & 6.72 & 3/4 \\
 & $\methodU$ & .86 & 4.03 & 4/4 & \textbf{1.13} & 6.45 & 4/4 \\
\bottomrule
\end{tabular}

\label{tab:confidence70-portfolio}
\end{table}

For the neural Bakery rule, lowering confidence from 95\% to 70\% increases
DKW stockout from 10.26\% to 12.41\%
and both Gaussian rules have 12.41\% stockout at 95\% confidence. We retain
95\% as the default and report 70\% as a sensitivity.

\FloatBarrier
\subsection{Context-dependent Safety Parameters}
\label{appendix:context-dependent-lambda}

We examine whether the safety adjustment can vary with the context. For
each validation sample, we form a standardized context vector
$\phi(\bx)$ containing an intercept, the five context coordinates, their
squares, and their pairwise products (21 coefficients in total). We set
$\lambda_\vartheta(\bx)=\operatorname{sigmoid}(\vartheta^\top\phi(\bx))$, where \(\operatorname{sigmoid}(u)=(1+e^{-u})^{-1}\),
and use the decision rule
$\omege_\vartheta(\bx)=(1-\lambda_\vartheta(\bx))
\omege^\pre(\bx)+\lambda_\vartheta(\bx)\omege_0(\bx)$.
The parameter is initialized near $\methodD$ calibrator. Using
the same 1,200 validation samples, we run 150 Adam steps with learning
rate $.05$ to minimize
\[
\widehat C_\val(\vartheta)
+\rho\bigl[\widetilde V_\tau(\vartheta)+M^{\methodD}-\alpha\bigr]_+^2
+\gamma\|\vartheta_{-0}\|_2^2,
\qquad
\widetilde V_\tau(\vartheta)
=\frac{1}{n_\val}\sum_{i=1}^{n_\val}
\operatorname{sigmoid}\!\left(
\frac{g(\omege_\vartheta(\bx_i^\val),\bz_i^\val)}{\tau}
\right),
\]
where $\vartheta_{-0}$ denotes the vector of
coefficients excluding the intercept; $\widehat C_\val$ is mean validation cost,
$M^{\methodD}=\sqrt{\log(1/\beta)/(2n_\val)}$,
$\alpha=.10$, and $\beta=.05$; $\tau$ is the smoothing bandwidth,
and $\rho,\gamma$ are penalty weights.

After each update, we evaluate the original violation indicator and
objective on validation data. Here $\widehat V_\val(\vartheta)$ is the
fraction of validation samples with
$g(\omege_\vartheta(\bx_i^\val),\bz_i^\val)>0$. We retain the
lowest-cost iterate satisfying
$\widehat V_\val(\vartheta)+M^{\methodD}\leq\alpha$ if it improves the
$\methodD$ calibrator rule's validation objective; otherwise we retain that
scalar rule. The independent 10,000-observation test sample is used only
for evaluation. The margin here matches the $\methodD$ calibrator margin
numerically.

\begingroup
\begin{table}[!htbp]
\centering
\caption{Context-dependent safety parameter versus $\methodD$ calibrator
at 95\% confidence. Objective is mean test cost for newsvendor (lower is
better) and mean test return (\%) for portfolio (higher is better).
Control and stress DGPs are pooled, with 400 paired repetitions per row.
Violation is the mean test violation rate (\%); the final column counts
context-dependent test passes. $\methodD$ calibrator passes all 400
repetitions in every row.}
\label{tab:context-dependent-lambda}
\small
\setlength{\tabcolsep}{5pt}
\begin{tabular}{llrrrrr}
\toprule
& & \multicolumn{2}{c}{Objective} & \multicolumn{2}{c}{Violation (\%)} & \\
Application & Class & $\methodD$ & Context & $\methodD$ & Context & Passes / 400 \\
\midrule
Newsvendor & Linear & 3.279 & 2.745 & 6.11 & 6.94 & 400 \\
& Neural & 1.688 & 1.612 & 5.58 & 7.26 & 399 \\
& RF--SAA & 2.080 & 1.737 & 5.91 & 6.96 & 395 \\
\midrule
Portfolio & Linear & 1.206 & 1.339 & 6.41 & 7.18 & 400 \\
& Neural & 1.202 & 1.334 & 6.35 & 7.01 & 400 \\
& RF--SAA & 1.047 & 1.288 & 6.39 & 7.84 & 398 \\
\bottomrule
\end{tabular}
\end{table}

Table~\ref{tab:context-dependent-lambda} uses one fixed pretrained rule
per application--DGP--class combination and 200 paired validation/test
repetitions for each DGP; 
In a separate
check with five independently pretrained rules per setting and ten paired
validation/test draws per rule, the mean gain over $\methodD$ calibrator is
positive in every setting. The contextual rule passes 599/600 tests in this
check, versus 600/600 for $\methodD$ calibrator. All pass counts use the
finite-test violation threshold.
\endgroup

\subsection{Global-VaR comparison}\label{sec:faithful-global-var}

We consider a contextual portfolio problem with a single global cost
threshold. For a return vector $\bz\in\RR^d$, let
$c\rbr{\omege,\bz}:=-\bz^\top\omege$. The decision rule chooses a
long-only, fully invested portfolio and solves
\[
 \min_{\omege\rbr{\cdot}\in\cH,\tau}\ \tau
 \quad\text{s.t.}\quad
 \PP\cbr{c\rbr{\omege\rbr{\bx},\bz}\leq\tau}\geq 1-\alpha,
 \qquad \omege\rbr{\bx}\geq0,
 \quad\1^\top\omege\rbr{\bx}=1\quad\text{a.s.}
\]
For any fixed decision rule, the smallest feasible threshold $\tau$ is
$\VaR_{1-\alpha}\rbr{c\rbr{\omege\rbr{\bx},\bz}}$, so this formulation
minimizes global value-at-risk over the decision-rule class.
We set $\alpha=.10$ and use the conditional Gaussian return model of
\citet{wang2023learning}, with $d=10$ assets and 20 context regimes sampled
independently and uniformly. At $N=1000$, the training data contain 240
fitting and 60 model-selection observations. Each method completes its
training and model-selection procedure once. We then use 200 paired
repetitions, each with 200 fresh validation samples and 500 test
observations. All methods receive the same training data and
validation/test draws in each repetition.

Our conformal and normalized Gaussian validation selectors $\methodC$ and
$\methodN$ calibrate the global threshold for the same neural pretrained
rule. Selector $\methodN$ uses $\beta=.05$. The portfolio
network applies an asset-scoring network with two 64-unit ReLU hidden
layers and converts the scores to portfolio weights by softmax.
Pretraining jointly learns this rule and a threshold through a smoothed
chance constraint. Calibration keeps the pretrained rule fixed and selects
$\tau$ from a solution path containing 100 training-loss quantiles and
$+\infty$. Selector $\methodC$ chooses the first threshold satisfying its
corrected empirical-risk criterion.

We compare with CPO \citep{patel2024conformal}, LRO
\citep{wang2023learning}, Hu-CRC \citep{hu2026conformal}, IDCC-E
\citep{chenreddy2022data}, and conformal risk training (CRT)
\citep{yeh2025conformal}. CPO learns a conditional generator, calibrates a
conformal uncertainty region, and solves a worst-case epigraph problem.
LRO learns a contextual ellipsoid through a robust solution map and an
outer CVaR constraint; we retain its five-step training budget. Our
global-$\tau$ Hu-CRC implementation learns an ellipsoid through smoothed
robustness training and selects a radius using validation data. IDCC-E is
our full-covariance ellipsoidal implementation of Integrated Deep Cluster
then Classify: it learns contextual clusters and ellipsoids, calibrates
regional coverage, and solves robust portfolios. CRT fine-tunes a
task-trained portfolio network through conformal risk control and applies
a fresh conformal correction to $\tau$ on each validation sample.

\begin{table}[!htbp]
\caption{Global-VaR comparison at $d=10$ and $N=1000$, averaged over 200
paired repetitions. $\bar\tau$ is the mean selected threshold; test VaR is
the mean empirical 90th percentile of cost on test data. Lower is better
for both. Passes count test samples with violation at most 10\%.
Time is a single measured wall time for training/model selection and all
200 validation/test pairs.}
\centering
\small
\begin{tabular*}{\textwidth}{@{\extracolsep{\fill}}lrrrrr@{}}
\toprule
Method & $\bar\tau$ & Test VaR & Violation (\%) & Passes / 200 & Time (s) \\
\midrule
Ours, $\methodC$ & $\mathbf{-.654}$ & $-.660$ & 9.687 & 125 & 4.6 \\
Ours, $\methodN$ & $-.601$ & $-.660$ & 5.753 & 191 & 16.1 \\
CPO & $.360$ & $-.551$ & .003 & 200 & 127.4 \\
LRO & $-.228$ & $-.521$ & 1.029 & 200 & 29.6 \\
Hu-CRC & $-.483$ & $-.520$ & 7.967 & 189 & 60.3 \\
IDCC-E & $-.053$ & $-.710$ & .004 & 200 & 34.0 \\
Yeh CRT & $-.635$ & $-.639$ & 9.936 & 109 & 24.3 \\
\bottomrule
\end{tabular*}

\label{tab:faithful-global-var}
\end{table}

Table~\ref{tab:faithful-global-var} shows that $\methodC$ attains the lowest
mean selected threshold, with 9.69\% mean violation and 125/200 test
passes. Selector $\methodN$ attains a lower mean selected threshold than
CPO, LRO, Hu-CRC, and IDCC-E, with 5.75\% mean violation and 191/200 test
passes. The two selectors have identical test VaR because they use the
same pretrained portfolio. IDCC-E has the lowest test VaR;
its substantially higher selected threshold illustrates the conservativeness
of its robust certificate. Both $\methodC$ and CRT control expected
violation across validation samples. CRT has mean violation close to 10\%
and 109/200 test passes. For a
continuous cost distribution, even the exact 90\% VaR produces a test
violation rate at most 10\% in approximately 54\% of 500-observation test
samples. The pass count therefore describes a finite-test diagnostic for
these different forms of risk control.

We measure complete pipeline times of 4.55 and 16.1 seconds for
$\methodC$ and $\methodN$, respectively. Complete calibration, including
prediction, path construction, validation evaluation, and selection, takes
.029 and 6.66 seconds across 200 repetitions. Each timed run reconstructs
the same pretrained rule; the measured pretraining times are 1.71 and
5.65 seconds. These single-run measurements illustrate the low incremental
cost of calibration.

\section{Fractional Knapsack and Alloy Allocation}
\label{appendix:additional-linear-applications}

We also evaluate two contextual stochastic linear optimization applications.
For fractional knapsack, let $\bz=(\br,\ba)$ denote the uncertain
reward and item-weight vectors. The decision rule allocates at most one unit
across five items and solves
\[
\begin{aligned}
\max_{\omege(\cdot)\in\cH}\quad &\EE\sbr{\br^\top\omege(\bx)}\\
\st\quad &\PP\cbr{\ba^\top\omege(\bx)\leq1}\geq.90,\qquad
\omege(\bx)\geq0,\quad\1^\top\omege(\bx)\leq1\quad\text{a.s.}
\end{aligned}
\]
Thus $c(\omege,\bz)=-\br^\top\omege$ and
$g(\omege,\bz)=\ba^\top\omege-1$. The reference rule is
\[\omege_0(\bx)=\bm{0},\]
which has zero resource use and
belongs to the decision set.

For alloy allocation, let $\bz=(\bq,\bA)$ denote procurement
costs and the uncertain contents of two metals supplied by four suppliers,
with $\ba_j^\top$ denoting row $j$ of $\bA$. The problem is
\[
\begin{aligned}
\min_{\omege(\cdot)\in\cH}\quad &\EE\sbr{\bq^\top\omege(\bx)}\\
\st\quad &\PP\cbr{\min_{j=1,2}\ba_j^\top\omege(\bx)\geq1}\geq.90,\qquad
\omege(\bx)\geq0,\quad\1^\top\omege(\bx)\leq3\quad\text{a.s.}
\end{aligned}
\]
Here $c(\omege,\bz)=\bq^\top\omege$ and
$g(\omege,\bz)=\max_{j=1,2}\{1-\ba_j^\top\omege\}$. The reference rule
is 
\[\omege_0(\bx)=(0,0,0,1.5).\] 
Since the fourth supplier contains at least $.70$ units of either metal per unit, purchasing 1.5 units from supplier four provides at
least $1.5\times.70=1.05$ units of each required metal, while respecting the
total procurement limit of 3. Therefore, this rule satisfies both requirements for every observation.

Each application uses five bounded context coordinates. The control DGP has
context-dependent coefficient means and constant noise amplitude; the stress
DGP adds an $x_1x_2$ interaction and scales the main coefficient-noise terms
by 1.5. Each linear and neural rule uses 3,600 pretraining observations.
We use 101 path candidates, $\alpha=.10$, and 100 paired repetitions with
1,200 validation and 2,000 test observations, holding trained models fixed.
Calibrator $\methodC$ controls expected violation; $\methodD$, $\methodN$,
and $\methodU$ use 95\% nominal confidence.
We compare with SPO-RC+ \citep{im2025smart} and an ICRC-based robust
optimization pipeline \citep{zhou2026inverse}.
The SPO-RC+ uncertainty set is fixed after the first validation draw;
the other methods recalibrate on each repetition's validation data.

\begingroup
\begin{table}[!htbp]
\caption{Mean objective / test violation (\%); reward is maximized for
knapsack and cost minimized for alloy. Deployment time is median
batch-amortized $\mu$s/context over 100 runs on the same CPU, including
prediction and any LP solve; linear/neural rows give ranges across
$\methodC/\methodD/\methodN/\methodU$. ICRC-RO uses a 90\% set-coverage certificate.}
\centering
\footnotesize
\renewcommand{\arraystretch}{.9}
\setlength{\tabcolsep}{2pt}
\begin{tabular}{lllcccccc}
\toprule
Application & DGP & Rule/method & Raw & $\methodC$ & $\methodD$ & $\methodN$ & $\methodU$ &
\shortstack{Run time.\\($\mu$s/context)} \\
\midrule
Knapsack & Control & Linear & 1.667/38.25 & 1.552/8.27 & 1.533/5.47 & 1.541/6.60 & 1.536/5.88 & 0.16--0.19 \\
 &  & Neural & 1.686/39.63 & 1.568/8.53 & 1.547/5.43 & 1.555/6.48 & 1.551/5.87 & 0.22--0.26 \\
 & & SPO-RC+ & \multicolumn{5}{c}{1.473/1.11} & 37.23 \\
 & & ICRC-RO & \multicolumn{5}{c}{1.421/0.24} & 61.82 \\
\addlinespace
 & Stress & Linear & 1.671/39.97 & 1.514/9.03 & 1.485/5.68 & 1.497/7.04 & 1.490/6.23 & 0.16--0.19 \\
 &  & Neural & 1.693/40.99 & 1.519/8.99 & 1.489/5.69 & 1.502/6.89 & 1.494/6.09 & 0.22--0.23 \\
 & & SPO-RC+ & \multicolumn{5}{c}{1.389/1.30} & 34.00 \\
 & & ICRC-RO & \multicolumn{5}{c}{1.300/0.89} & 58.53 \\
\addlinespace
Alloy & Control & Linear & 1.251/17.03 & 1.353/9.84 & 1.409/6.31 & 1.385/7.73 & 1.387/7.62 & 0.18--0.20 \\
 &  & Neural & 1.187/19.45 & 1.342/9.80 & 1.401/6.35 & 1.377/7.69 & 1.380/7.50 & 0.24--0.26 \\
 & & SPO-RC+ & \multicolumn{5}{c}{1.379/1.45} & 44.00 \\
 & & ICRC-RO & \multicolumn{5}{c}{1.414/0.17} & 44.20 \\
\addlinespace
 & Stress & Linear & 1.293/22.20 & 1.489/9.57 & 1.548/6.15 & 1.525/7.39 & 1.531/7.08 & 0.18--0.20 \\
 &  & Neural & 1.227/23.30 & 1.463/9.68 & 1.524/6.25 & 1.498/7.62 & 1.506/7.19 & 0.25--0.26 \\
 & & SPO-RC+ & \multicolumn{5}{c}{1.497/0.91} & 45.10 \\
 & & ICRC-RO & \multicolumn{5}{c}{1.524/0.31} & 45.67 \\
\bottomrule
\end{tabular}
\label{tab:additional-linear-applications}
\end{table}

The set-certified ICRC pipeline is conservative in these experiments,
with operational violation well below the target. Calibrator $\methodC$
attains better objectives than ICRC-RO under its expected-violation
guarantee; SPO-RC+ remains competitive for alloy. Our rules deploy
substantially faster through forward evaluation and interpolation,
whereas RO requires a per-context LP solve.
\label{iclr:appendix-end}
\par
\endgroup

\clearpage

\end{document}